\documentclass[10pt]{article}
\pdfoutput=1

\usepackage[a4paper]{geometry}
\usepackage{verbatim}
\usepackage{soul}
\usepackage{bm}
\usepackage{amssymb}
\usepackage{amsthm}
\usepackage{mathtools}
\usepackage{siunitx}
\usepackage{graphicx}
\usepackage{booktabs}
\usepackage{algorithm}
\usepackage{algpseudocode}
\usepackage[colorlinks,linkcolor=blue]{hyperref}
\usepackage{tikz}
\usetikzlibrary{arrows.meta,positioning,calc}

\algrenewcommand\algorithmicrequire{\textbf{Input:}}
\algrenewcommand\algorithmicensure{\textbf{Output:}}
\DeclareMathOperator*{\diag}{diag}
\DeclareMathOperator{\AI}{A.I.}
\newcommand{\R}{\mathbb{R}}
\newcommand{\E}{\mathbb{E}}
\newcommand{\Var}{\mathrm{Var}}
\newcommand{\cT}{\mathcal{T}}
\newcommand{\transp}{\top}
\DeclarePairedDelimiter\abs{\lvert}{\rvert}
\newcommand{\norm}[1]{\abs{\abs{#1}}}
\newcommand{\kl}[1]{\left( #1 \right)}
\newcommand{\ek}[1]{\left[ #1 \right]}
\theoremstyle{definition}
\newtheorem{definition}{Definition}[section]
\newtheorem{example}[definition]{Example}
\theoremstyle{plain}
\newtheorem{assumption}[definition]{Assumption}
\newtheorem{theorem}[definition]{Theorem}
\newtheorem{lemma}[definition]{Lemma}
\numberwithin{equation}{section}
\numberwithin{figure}{section}
\numberwithin{table}{section}
\makeatletter\let\c@figure\c@table\makeatother

\title{Causal discovery in linear models \\ via principal skewness analysis\\[.5cm]
}
\author{Matthias Schneider\thanks{Institute of Mathematics, University of Augsburg, 86159 Augsburg, Germany} \and Alexandros Grosdos${}^*$ \and Andr\'e Uschmajew\thanks{Institute of Mathematics \& Centre for Advanced Analytics and Predictive Sciences, University of Augsburg, 86159 Augsburg, Germany}}
\date{}

\begin{document}

\maketitle

\begin{abstract}
The problem of recovering the weight matrix of a linear structural equation model with an underlying directed acyclic graph from empirical observations can be reformulated as the estimation of a linear mixing model with a specially structured mixing matrix. Under the assumptions of non-Gaussianity and independence of the sources, this problem can be addressed using independent component analysis. In this work, we compare standard ICA approaches based on fourth-order cumulants with principal skewness analysis based on third-order moments. The proposed method computes an orthogonal tensor decomposition of the whitened third-order moment tensor using a simultaneous higher-order power method. For source distributions with sufficiently large skewness, the empirical estimation error of the third-order moment tensor can be substantially smaller than that of the fourth-order cumulant tensor. Our theoretical analysis and numerical experiments indicate that this advantage can lead to more accurate recovery of the mixing and weight matrices. In the numerical settings considered, the proposed method outperforms standard fourth-order approaches when the magnitudes of the third moments are sufficiently large.
\end{abstract}

\section{Introduction}

Let $X_1, \dots, X_n$ be random variables that are modeled according to a linear structural equation model (SEM). In statistics, such models encode (linear) causal dependencies between observables based on a directed graph~\cite{Bollen:1989,Hoyle:2023}. Each random variable $X_i$ represents a vertex in that graph and satisfies a linear equation of the form
\begin{equation}
\label{eq structural equation}
    X_i = \sum_{j \neq i} \lambda_{ij}X_j + \varepsilon_i.
\end{equation}
Here, $\varepsilon_i$ are unobserved random variables called \emph{sources}, which account for latent causes. Each $\lambda_{ij} \in \R$ represents the \emph{weight} of the (directed) edge pointing from $X_j$ to $X_i$. In particular, $\lambda_{ij}= 0$ whenever there is no such edge. The system of linear equations described in~\eqref{eq structural equation} can be written in matrix notation as
\begin{equation}
\label{eq SEM raw}
    \mathbf{x} = \mathbf{\Lambda} \mathbf{x} + \boldsymbol{\varepsilon},
\end{equation}
with the random vector $\mathbf{x} = [X_1, \dots, X_n]^{\transp} \in \R^n$, the weighted adjacency matrix $\mathbf{\Lambda} = \ek{\lambda_{ij}} \in \R^{n \times n}$, and a random source vector $\boldsymbol{\varepsilon} = [\varepsilon_1, \dots, \varepsilon_n]^\transp \in \R^{n}$.

Originating in social sciences, SEMs have a vast number of applications in statistics and come with many interesting mathematical problems. For example, a central task in statistical causal discovery is to infer the underlying causal graph and the weights from the statistics of the observed vector $\mathbf{x}$. For the linear model~\eqref{eq SEM raw}, finding the causal graph means estimating the weight matrix~$\mathbf{\Lambda}$, and in particular deciding the position of non-zero entries. Since $\boldsymbol{\varepsilon}$ is not explicitly observable, this requires additional assumptions. In this work, we assume that our SEM is a~\emph{linear non-Gaussian acyclic model} (LiNGAM) as introduced in~\cite{shimizu:2006}; see also the recent survey~\cite{Shimizu:2022}. The LiNGAM assumes (i) that the underlying graph is a directed acyclic graph (DAG), and (ii) that the error vector $\boldsymbol{\varepsilon}$ is non-Gaussian.

The fact that $\mathbf{\Lambda}$ represents a DAG immediately implies strong structural properties. In particular, any DAG with weight matrix $\mathbf{\Lambda}$ is isomorphic to some other DAG with a strictly lower triangular (i.e.~with zero diagonal) weight matrix $\mathbf{\Lambda}'$ through a relabeling of the vertices. In other words, $\mathbf{\Lambda} = \mathbf{P}\mathbf{\Lambda}' \mathbf{P}^\transp$ for some permutation matrix $\mathbf{P} \in \mathbb{R}^{n \times n}$. Therefore, $\mathbf{I} - \mathbf{\Lambda} = \mathbf{P}(\mathbf{I} - \mathbf{\Lambda}')\mathbf{P}^\transp$ is an invertible matrix and equation~\eqref{eq SEM raw} can be rearranged as
\begin{equation}
\label{eq ICA}
    \mathbf{x} = \mathbf{A} \boldsymbol{\varepsilon}
\end{equation}
with the (unobserved) \emph{mixing matrix}
\begin{equation}
\label{eq mixing matrix}
    \mathbf{A} \coloneqq (\mathbf{I} - \mathbf{\Lambda})^{-1}.
\end{equation}
Note that $\mathbf{A} = \mathbf{P}(\mathbf{I} - \mathbf{\Lambda}')^{-1}\mathbf{P}^\transp$ is congruent to a lower triangular matrix with ones on the diagonal under permutation. In particular, $\mathbf{A}$ has itself ones on the diagonal which is an important structural property. For a study of the LiNGAM from the perspective of algebraic geometry we also refer to~\cite{Drton:2023}.

\begin{example}
\label{example: five node DAG}
  Let $\mathbf{x} = [ X_1, X_2, X_3, X_4, X_5 ]^\transp$ be a random vector whose components are modeled according to the SEM which is described by the DAG illustrated in Figure
  \ref{fig dag_x1x2x3x4}.
  \begin{figure}[t]
    \centering
    \begin{tikzpicture}[
        >=Stealth,
        node distance=28mm,
        var/.style={circle, draw, minimum size=8mm, inner sep=0pt}
      ]
      \node[var] (X1) {$X_1$};
      \node[var, right=of X1] (X2) {$X_2$};
      \node[var, right=of X2] (X3) {$X_3$};
      \node[var] (X4) at ($(X2)!0.5!(X3) + (0,1.5)$) {$X_4$};
      \node[var] (X5) at ($(X1)!0.5!(X2) + (0,1.5)$) {$X_5$};

      \draw[->, thick] (X1) -- node[sloped,above] {$\lambda_{21}$} (X2);
      \draw[->, thick] (X1) -- node[sloped,above] {$\lambda_{51}$} (X5);
      \draw[->, thick] (X2) -- node[sloped,above] {$\lambda_{32}$} (X3);
      \draw[->, thick] (X4) -- node[sloped,above] {$\lambda_{24}$} (X2);
      \draw[->, thick] (X4) -- node[sloped,above] {$\lambda_{34}$} (X3);
    \end{tikzpicture}
    \caption{Example of a DAG defining an SEM.}
    \label{fig dag_x1x2x3x4}
  \end{figure}
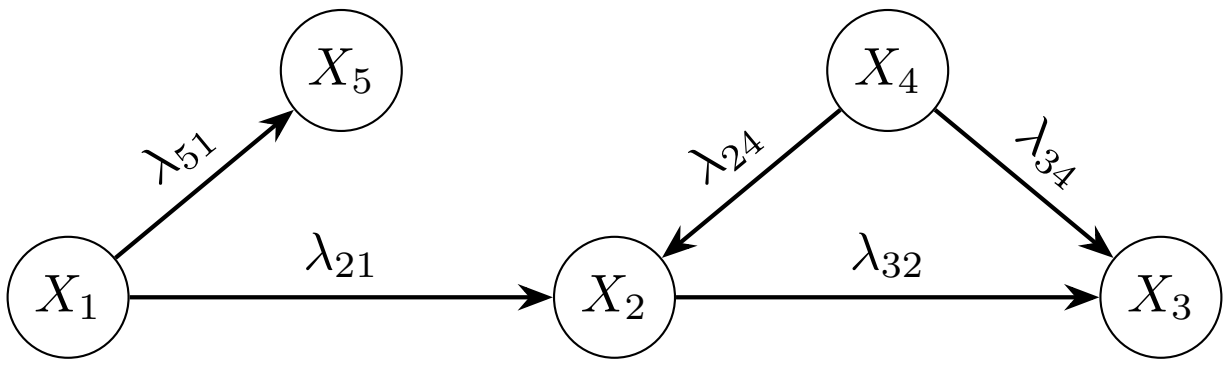
  The corresponding linear structural equations are
  \begin{equation*}
      X_1 = \varepsilon_1, \quad X_2 = \lambda_{21} X_1 + \lambda_{24} X_4 + \varepsilon_2, \quad
      X_3 = \lambda_{32} X_2 + \lambda_{34} X_4 + \varepsilon_3, \quad X_4 = \varepsilon_4, \quad X_5 = \lambda_{51} X_1 +  \varepsilon_5.
  \end{equation*}
  The weight matrix is therefore
  \begin{equation*}
    \mathbf{\Lambda} =
    \begin{bmatrix}
    0               & 0             & 0  & 0            & 0 \\
    \lambda_{21}    & 0             & 0  & \lambda_{24} & 0 \\
    0               & \lambda_{32}  & 0  & \lambda_{34} & 0 \\
    0               & 0             & 0  & 0            & 0 \\
    \lambda_{51}    & 0             & 0  & 0            & 0
    \end{bmatrix},
   \end{equation*}
   and consequently
   \begin{equation*}
    \mathbf{A} = (\mathbf{I} - \mathbf{\Lambda})^{-1} =
    \begin{bmatrix}
    1                         & 0             & 0 & 0                                       & 0 \\
    \lambda_{21}              & 1             & 0 & \lambda_{24}                            & 0 \\
    \lambda_{21}\lambda_{32}  & \lambda_{32}  & 1 & \lambda_{24}\lambda_{32} + \lambda_{34} & 0 \\
    0                         & 0             & 0 & 1                                       & 0 \\
    \lambda_{51}              & 0             & 0 & 0                                       & 1
    \end{bmatrix}.
  \end{equation*}
    The off-diagonal entries of $\mathbf{A}$ directly correspond to the sums of directed paths between the nodes in our graph. For example, the entry $\lambda_{24}\lambda_{32} + \lambda_{34}$ of that matrix nicely shows that the total effect from $X_4$ to $X_3$ consists of a direct path ($\lambda_{34}$) and another path through $X_2$ ($\lambda_{24}\lambda_{32}$).
\end{example}

Based on~\eqref{eq ICA}, finding the weight matrix $\boldsymbol{\Lambda}$ in LiNGAM from observations of $\mathbf{x}$ is equivalent to finding the mixing matrix $\mathbf{A}$. From this viewpoint, the LiNGAM model presents itself as a special case of \emph{independent component analysis} (ICA) which deals exactly with the problem of finding linearly independent vectors (the columns of $\mathbf{A}$) from sampled (non-Gaussian) linear combinations of them. We refer to~\cite{Lathauwer:2000a} for a short introduction to ICA and to~\cite{ICA} for a monograph. Usually, for a general mixing matrix $\mathbf{A}$, ICA can identify its columns only up to permutation and scaling. However, the special DAG structure~\eqref{eq mixing matrix} in LiNGAM actually makes it possible to find the correct permutation and scaling as well. A general procedure for estimating $\mathbf {\Lambda}$ in LiNGAM via ICA hence consists of two steps~\cite{shimizu:2006}. First, one identifies a column permuted version of the mixing matrix using ICA. Then, in a second step, one finds the correct permutation and scaling by exploiting the acyclic structure of the underlying graph.

In this work, we consider mainly the first step of the above estimation procedure, that is, the identification of the columns of the mixing matrix up to permutation and scaling. One of the most efficient methods for ICA is the \emph{FastICA} algorithm originally presented in~\cite{hyv:1999}; see also~\cite[Chapter~8]{ICA}. It is an iterative fixed point algorithm that aims at finding an orthogonal matrix that maximizes the kurtosis of the data after whitening. It can be alternatively described as a \emph{simultaneous higher-order power method} (simultaneous HOPM) for computing an \emph{orthogonal CP decomposition} (ODECO) of the empirical fourth-order cumulant tensor (of the whitened data). While FastICA is a standard method which is generally applicable for independent and non-Gaussian mixing models, it can be improved in special settings. One such setting arises when the single entries $\varepsilon_j$ in the source vector $\boldsymbol{\varepsilon}$ have non-negligible third moments. In this case, one can compute the orthogonal components of the whitened mixing matrix by maximizing the skewness of the data. In terms of tensor decomposition this can again be stated as fitting an ODECO model to the empirical third-order moment tensor of the whitened samples. Such an approach has been proposed under the name~\emph{principal skewness analysis} (PSA) in~\cite{Geng:2014} for applications in source separation. The underlying iterative algorithm is in essence equivalent to the vector version of the HOPM combined with deflation~\cite{Anandkumar:2014}. A more efficient variant called \emph{FastPSA} has been presented very recently~\cite{Gao:2025} and is also based on the same idea of computing the single ODECO components one after another.

The goal of the present paper is to apply the PSA approach for the ICA estimation of LiNGAM models under the assumption of non-vanishing third moments. The motivating idea is that for distributions with pronounced third moments the empirical estimation of the third-order moment tensor can be more accurate than estimating the fourth-order cumulant tensor, which in turn leads to better recovery of tensor decompositions. We observe that our proposed PSA method requires fewer samples for the same target accuracy than FastICA. This seems important in applications of LiNGAM with a limited number of available samples as can be assumed to be frequently the case in, e.g., social sciences. The assumption on non-vanishing third moments is arguably restrictive and stronger than the non-Gaussianity assumption in standard ICA-LiNGAM.  In particular, this assumption not only excludes Gaussian sources, but also symmetric non-Gaussian ones. On the other hand, skewed distributions are expected to be reasonable in many applications, for instance in health~\cite{hyvarinen:2013} and social sciences~\cite{Bono:2017}. To the best of our knowledge, a comparison between third moment and fourth cumulant approaches for estimating LiNGAM has not been reported in the literature so far. As a part of our contribution we employ a simultaneous HOPM variant of the PSA algorithm called \emph{PolarPSA} that computes all ODECO components in parallel. We found this version to perform better than the FastPSA algorithm in~\cite{Gao:2025} which extracts single components using deflation and seems more biased by initializations.

While our comparison of PSA and FastICA in principle addresses general ICA problems, we should note that in the context of LiNGAM the DirectLiNGAM~\cite{shimizu:2011} method provides a viable alternative and de facto benchmark for small graph sizes $n$. Unlike ICA based algorithms, DirectLiNGAM identifies the causal ordering by iteratively finding an exogenous variable (variable with no incoming edge) and then deflating the model by removing the influence of this variable through least squares regression. The remaining parameters are then estimated using classical covariance-based approaches. As confirmed by some of our numerical experiments, DirectLiNGAM can yield extremely accurate estimates when applicable and outperform ICA-based methods. However, its computational cost increases significantly with the graph size~\cite[Section~4, Table~2]{shimizu:2011}, quickly making this approach infeasible for large networks.
Such networks arise, for instance, in gene regulatory network reconstruction, where causal relationships among hundreds or thousands of genes may be of interest, and in neuroscience,
where causal interactions between numerous brain regions are investigated~\cite{Zhang:2020}. Proposed modifications of DirectLiNGAM for handling such high-dimensional problems may operate on subsets of nodes~\cite{Wang:2020} or exploit GPU-based parallelization~\cite{Akinwande:2024}. In this work, we instead focus on computationally efficient ICA-based approaches as an attractive alternative for large-scale LiNGAM estimation.

The rest of the paper is organized as follows. In Section~\ref{section identification} we recall the main ideas underlying ICA and LiNGAM from a perspective of tensor decomposition. In particular, in Section~\ref{subsection Third moment power method} we derive the proposed PolarPSA estimation algorithm as a simultaneous HOPM for whitened third-order moment tensors, and explain the differences with FastICA in Section~\ref{subsection Comparison with FastICA}. Section~\ref{section empirical method} is devoted to the practical realization based on empirical data and discusses the influence of the source moments on the empirical error. Numerical experiments illustrating the behavior of the proposed method in comparison with FastPSA and FastICA are presented in Section~\ref{section numerical experiments}.

\section{Identifying causal mixing models via third moments}
\label{section identification}

For a vector $\mathbf{z} \in \R^n$, we denote by $\mathbf{z}^{\otimes 3}$ the threefold outer product $\mathbf{z} \otimes \mathbf{z} \otimes \mathbf{z} \in \R^{n \times n \times n}$. This is a symmetric rank-one tensor with entries $z_{i}z_{j}z_{k}$ for $i,j,k=1,\dots,n$. Let $\mathbf{a}_1,\dots,\mathbf{a}_n$ denote the columns of the mixing matrix $\mathbf{A}$ in~\eqref{eq mixing matrix}. The third-order moment tensor of~\eqref{eq ICA} is given by
\[
    \cT^{(3)} \coloneqq \E\ek{\mathbf{x}^{\otimes 3}}
    = \E\ek{\kl{\mathbf{A} \boldsymbol{\varepsilon}}^{\otimes 3}}
    = \sum_{j=1}^{n}\sum_{k=1}^{n}\sum_{l=1}^{n}\E\ek{\varepsilon_{j} \varepsilon_{k} \varepsilon_{l}} \cdot \mathbf{a}_j \otimes \mathbf{a}_k \otimes \mathbf{a}_l.
\]
The last expression is known as a \emph{Tucker decomposition} of the third-order tensor $\cT^{(3)}$. The goal is to recover the vectors $\mathbf{a}_1,\dots,\mathbf{a}_n$ from $\cT^{(3)}$. However, in general, the Tucker decomposition is highly non-unique. Therefore, we make the following crucial assumption on the source vector $\boldsymbol{\varepsilon}$.

\begin{assumption}
\label{assumption}
    The entries $\varepsilon_i$ of the source vector $\boldsymbol{\varepsilon}$ are mutually independent centered variables with non-vanishing third moments:
    \[
        \mu_3(\varepsilon_j) \coloneqq \mathbb{E}\ek{\varepsilon_j^3} \neq 0, \qquad j=1,\dots,n.
    \]
\end{assumption}

Let us first remark that the centering assumption is not restrictive. Since the relation between the observed variable~$\mathbf{x}$ and the (unknown) sources $\boldsymbol{\varepsilon}$ is linear, we can center the observed variable~$\mathbf{x}$ by subtracting its mean which will also center $\boldsymbol{\varepsilon}$. In practice, we only deal with empirical data anyway and can simply subtract the empirical mean. 

In comparison, the assumption on non-vanishing third moments, or equivalently non-zero skewness, arguably imposes a certain restriction and is stronger than the non-Gaussianity assumption in standard ICA. The technical reason for requiring Assumption~\ref{assumption} in this work is that it implies 
\[
    \E\ek{\varepsilon_{i} \varepsilon_{j} \varepsilon_{k}} = 0 \qquad \text{unless } i=j=k.
\] 
Therefore, we obtain
\begin{equation}
\label{eq third moment}
    \cT^{(3)} = \sum_{j=1}^{n} \mu_3(\varepsilon_j) \cdot \mathbf{a}_j^{\otimes 3}.
\end{equation}
This representation of $\cT^{(3)}$ is called a \emph{(symmetric) CP decomposition} and provides much more structure than just a Tucker decomposition.

\subsection{Identifiability of components}

The fact that $\cT^{(3)}$ admits a symmetric CP decomposition~\eqref{eq third moment} under the given assumptions allows us to identify the vectors $\mathbf a_i$ from well-known uniqueness results for such tensor decompositions. In particular, the following result is an application of Kruskal's uniqueness condition for CP decompositions~\cite{Kruskal:1977}.

\begin{theorem}
\label{thm uniqueness up to permutation}
    Let $\mathbf{x}$ satisfy the linear mixing model~\eqref{eq ICA} under Assumption~\ref{assumption} and with an invertible mixing matrix $\mathbf{A}$. Then for any rank-$n$ symmetric CP decomposition
    \[
        \cT^{(3)} = \sum_{j=1}^{n} \mathbf{b}_j^{\otimes 3}
    \]
    of the third-order moment tensor $\cT^{(3)} \coloneqq \E\ek{\mathbf{x}^{\otimes 3}}$, the matrix $\mathbf B = [\mathbf b_1,\dots,\mathbf b_n]$ satisfies
    \begin{equation}
    \label{eq factor third moment}
        \mathbf{B} = \mathbf{A}\mathbf{D}_3\mathbf{P}
    \end{equation}
    for some permutation matrix $\mathbf{P} \in \R^{n \times n}$ and diagonal matrix $\mathbf{D}_3 \coloneqq \diag( \mu_3(\varepsilon_{1})^{1/3},\dots, \mu_3(\varepsilon_{n})^{1/3} )$.
\end{theorem}

\begin{proof}
    We can write~\eqref{eq third moment} as $\cT^{(3)} = \sum_{j=1}^n \bar{\mathbf{a}}_j^{\otimes 3}$ with $\bar{\mathbf A} = [\bar{\mathbf a}_1,\dots,\bar{\mathbf a}_n] = \mathbf{A}\mathbf{D}_3$. Since by assumption this matrix is non-singular, the conditions in~\cite[Theorem~3a]{Kruskal:1977} are satisfied and state that
    \[
        \mathbf{B} = \bar{\mathbf{A}} \bar{\mathbf{D}} \mathbf{P}
    \]
    for some permutation matrix $\mathbf{P}$ and invertible diagonal matrix $\bar{\mathbf{D}}$. Hence
    \[
        \cT^{(3)} = \sum_{j=1}^n \mathbf{b}_j^{\otimes 3} = \sum_{j=1}^n \bar{d}_{\sigma(j),\sigma(j)} \bar{\mathbf{a}}_j^{\otimes 3}
    \]
    for some permutation $\sigma$ of $(1,\dots,n)$. As the $\bar{\mathbf{a}}_j^{\otimes 3}$ are linearly independent, a comparison with~\eqref{eq third moment} shows that all $\bar{d}_{jj} = 1$, hence $\bar{\mathbf D} = \mathbf I$ and $\mathbf{B} = \bar{\mathbf{A}} \mathbf{P} = \mathbf{A} \mathbf{D}_3 \mathbf{P}$ as asserted.
\end{proof}

Theorem~\ref{thm uniqueness up to permutation} provides the central identification step: by computing a symmetric CP decomposition of the third-order moment tensor $\cT^{(3)}$,  we can find the columns of the mixing matrix~$\mathbf{A}$ up to permutation and scaling. This ambiguity is standard in linear ICA and mixing models~\cite{Comon:1994,shimizu:2006}.

At the same time, it is also a well-known fact that the covariance matrix of $\mathbf{x}$ alone does not allow to recover the mixing components (up to permutation and scaling). In other words, higher-order information is strictly necessary. For the sake of completeness, let us derive this fact through a similar lens of symmetric CP decomposition. Under Assumption~\ref{assumption} (or even weaker assumptions), the covariance matrix of the random vector $\mathbf{x}$ from~\eqref{eq ICA} satisfies
\begin{equation}
\label{eq second moment}
    \boldsymbol{\Sigma} \coloneqq \E[\mathbf{x}\mathbf{x}^\transp] = \mathbf{A} \E[\boldsymbol{\varepsilon}\boldsymbol{\varepsilon}^\transp] \mathbf{A}^\transp = (\mathbf{A} \mathbf{D}_2) (\mathbf{A} \mathbf{D}_2)^\transp = \sum_{j=1}^{n} \mu_2(\varepsilon_j) \cdot \mathbf{a}_j^{\otimes 2},
\end{equation}
where $\mathbf{D}_2 \coloneqq \E[\boldsymbol{\varepsilon}\boldsymbol{\varepsilon}^\transp]^{1/2} = \diag( \mu_2(\varepsilon_{1})^{1/2},\dots, \mu_2(\varepsilon_{n})^{1/2})$ with second moment $\mu_2(\varepsilon) \coloneqq \E [\varepsilon^2]$. This is the matrix analog to the symmetric CP decomposition~\eqref{eq third moment}. However, while the factors in the symmetric CP tensor decomposition are unique up to permutation and scaling (under the given assumptions), symmetric matrix factorizations are only unique up to orthogonal transformations in general. Specifically, assuming $\mathbf A$ is invertible, then by~\eqref{eq second moment} $\boldsymbol{\Sigma}$ admits a factorization of the form $\boldsymbol{\Sigma} = \mathbf{C} \mathbf{C}^\transp$ for some matrix $\mathbf{C} \in \mathbb{R}^{n \times n}$ if and only if
\begin{equation}
\label{eq factor second moment}
    \mathbf{C} = \mathbf{A}\mathbf{D}_2\mathbf{Q},
\end{equation}
for some orthogonal matrix $\mathbf{Q}$, and not just a permutation matrix. This is the main difference which prohibits recovering the mixing components from a decomposition of $\boldsymbol{\Sigma}$ alone.

Note that even imposing the additional structure~\eqref{eq mixing matrix} of a LiNGAM mixing matrix can in general not fix the ``non-identifiability'' from second moments. To see this, it is enough to take a Cholesky factorization of $\boldsymbol{\Sigma} = \mathbf{L} \mathbf{L}^\transp$ with non-singular lower triangular matrix $\mathbf{L}$. Writing $\mathbf{L} = \bar{\mathbf{L}}\bar{\mathbf{D}}$ where $\bar{\mathbf{D}}$ is positive diagonal and $\bar{\mathbf{L}}$ is lower triangular with unit diagonal, and defining $\bar{\mathbf{\Lambda}} \coloneqq \kl{\mathbf{I} - {\bar{\mathbf{L}}}^{-1}}$, we obtain a strictly lower triangular weight matrix $\bar{\mathbf{\Lambda}}$ of a DAG which satisfies
\[
    \boldsymbol{\Sigma} = [(\mathbf{I} - \bar{\mathbf{\Lambda}})^{-1} \bar{\mathbf{D}} ]  [(\mathbf{I} - \bar{\mathbf{\Lambda}})^{-1} \bar{\mathbf{D}} ]^\transp.
\]
However, the original $\mathbf A =  (\mathbf{I} - \mathbf{\Lambda})^{-1}$ is not necessarily a column permutation of a lower triangular matrix. Indeed, applying the same construction after arbitrarily relabeling the observed vertex variables produces different DAGs but with the same covariance matrix. This corresponds to the covariance equivalence introduced in~\cite{Drton:2018} and shows that even for LiNGAM, $\boldsymbol{\Sigma}$ alone does not uniquely determine the underlying DAG (or causality) structure of a linear SEM. 

\subsection{Whitening and orthogonal decomposition}

While the second order moment (covariance) matrix $\boldsymbol{\Sigma}$ is not sufficient to find the mixing components, it can still provide useful information about the geometry of the CP component directions of the third-order moment tensor. In particular, following~\cite{Anandkumar:2014}, it can be used to transform $\cT^{(3)}$ into an orthogonally decomposable (ODECO) tensor. This procedure is commonly known as \emph{whitening}~\cite{hyv:1999,ICA, Anandkumar:2014} and is a crucial preprocessing step for the numerical computations.

Let 
\begin{equation}
\label{eq covariance factorization}
    \E[\mathbf{x}\mathbf{x}^\transp] = \mathbf{C}\mathbf{C}^\transp
\end{equation}
be a factorization of the covariance matrix, for example a Cholesky factorization, and define
\begin{equation}
\label{eq whitening}
    \mathbf{z} \coloneqq \mathbf{C}^{-1}\mathbf{x}
\end{equation}
which is called the whitening transformation. Then
\[
    \E[\mathbf{z}\mathbf{z}^\transp] = \mathbf{C}^{-1} \E[\mathbf{x}\mathbf{x}^\transp] \mathbf{C}^{-\transp} = \mathbf{I},
\]
so $\mathbf{z}$ is isotropic. Note that the whitening transformation is not unique, since different factorizations in~\eqref{eq covariance factorization} may yield different whitening matrices $\mathbf{C}^{-1}$ . However, these matrices differ only by an orthogonal transformation. Indeed, by~\eqref{eq factor second moment}, $\mathbf C = \mathbf{A}\mathbf{D}_2\mathbf{Q}$ and hence
\[
\mathbf z = \mathbf{C}^{-1} \mathbf x = \mathbf Q^\transp \mathbf{D}_2^{-1} \mathbf{A}^{-1} \mathbf{A} \boldsymbol{\varepsilon} = \mathbf Q^\transp \mathbf{D}_2^{-1} \boldsymbol{\varepsilon}.
\]
This shows that $\mathbf z$ follows a linear mixing model for a mixing matrix with pairwise orthogonal columns and the same source vector. This proves the following lemma regarding third moments.

\begin{lemma}
    Under Assumption~\ref{assumption}, let $\mathbf{q}_1, \dots, \mathbf{q}_n$ be the columns of the orthogonal matrix $\mathbf{Q}^\transp$ from~\eqref{eq factor second moment}. Then the third-order moment tensor of the whitened random vector satisfies
    \begin{equation}
    \label{eq ODECO third moment}
        \cT^{(3)}_{\mathbf z} \coloneqq \E[\mathbf{z}^{\otimes 3}] = \sum_{j=1}^{n} \gamma_j \cdot \mathbf{q}_j^{\otimes 3}, \qquad \gamma_j \coloneqq \frac{\mu_3(\varepsilon_j)}{\mu_2(\varepsilon_j)^{3/2}} \neq 0.
    \end{equation}
    In particular, $\cT^{(3)}_{\mathbf z}$ is an \emph{ODECO} tensor.
\end{lemma}

Once an ODECO decomposition of $\cT^{(3)}_{\mathbf z}$ is found, we apply \emph{inverse whitening} by multiplying with $\mathbf{C}$ to recover the symmetric CP decomposition of
\[
\cT^{(3)} = \E[(\mathbf{C}\mathbf{z})^{\otimes 3}] = \sum_{j=1}^{n} \gamma_j \cdot (\mathbf{C}\mathbf{q}_j)^{\otimes 3}.
\]
This approach to ICA via ``diagonalization'' of the third-order moment ODECO tensor $\cT^{(3)}_{\mathbf z}$ has been called principal skewness analysis (PSA) in~\cite{Geng:2014}.

\subsection{Simultaneous higher-order power method}
\label{subsection Third moment power method}

After whitening, the third-order moment tensor admits the orthogonal CP decomposition given in~\eqref{eq ODECO third moment}. This ODECO structure makes the computation of the CP decomposition considerably simpler and more robust than in the general case. In fact, (exact) ODECO decompositions can be numerically recovered by several variants of the higher-order power method. The method proposed below is also known as the \emph{simultaneous power iteration}~\cite{WangLu:2017} except that we use the polar decomposition instead of QR for orthogonalizing iterates. Since we apply it to the third-order moment tensor $\cT^{(3)}_{\mathbf z}$ of the whitened variables in order to diagonalize it, we will refer to it as \emph{polar factor based principal skewness analysis} (PolarPSA).

To derive it, first recall the classical higher-order power method. It takes an arbitrary unit vector $\mathbf{w}^{(0)} \in \R^n$ as initialization. One step of the iteration is then given by
\begin{equation}
\label{eq PSA iteration}
    \widetilde{\mathbf{w}}^{(\ell + 1)} = \cT^{(3)}_{\mathbf z} \cdot (\mathbf{I}, \mathbf{w}^{(\ell)}, \mathbf{w}^{(\ell)}) = \sum_{j=1}^{n} \gamma_j \left( \mathbf{q}_j^\transp \mathbf{w}^{(\ell)} \right)^2 \mathbf{q}_j,
    \qquad
    \mathbf{w}^{(\ell + 1)} = \frac{\widetilde{\mathbf{w}}^{(\ell + 1)}}{\norm{\widetilde{\mathbf{w}}^{(\ell + 1)}}},
\end{equation}
where the notation $\cT^{(3)}_{\mathbf z} \cdot (\mathbf{I}, \mathbf{w}^{(\ell)}, \mathbf{w}^{(\ell)})$ indicates the multilinear tensor-times-matrix (or vector) product, that is, in the given case the vector $\mathbf{w}^{(\ell)}$ is multiplied from two sides to the (symmetric) tensor $\cT^{(3)}_{\mathbf z}$. Note that
\begin{equation}
\label{eq contraction mean}
    \cT^{(3)}_{\mathbf z} \cdot (\mathbf{I}, \mathbf{w}^{(\ell)}, \mathbf{w}^{(\ell)}) = \E[\mathbf{z} (\mathbf w^{(\ell)\transp} \mathbf z)^2],
\end{equation}
which shows that in practice this operation can be estimated by an empirical mean over samples and does not require to form any tensor (see Section~\ref{section empirical method}). Observing that~\eqref{eq PSA iteration} is an expansion of the iterates into the orthonormal basis of the normalized components $\mathbf{q}_1,\dots,\mathbf{q}_n$ and can be inductively expanded, one is led to the following result~\cite[Lemma~5.1]{Anandkumar:2014}: under the condition that the weighted projections on the initialization vector 
\[
    \abs{\gamma_j \mathbf{q}_j^\transp \mathbf{w}^{(0)} }, \qquad j=1,\dots,n,
\]
have a unique largest element, the sequence $\mathbf{w}^{(\ell)}$ converges for $\ell \to \infty$ quadratically to the corresponding orthogonal component $\mathbf{q}_j$, up to sign. Usually only very few steps are required for numerical convergence. By repeating this procedure $n$ times, with a deflation step between the component extractions, one eventually obtains the complete ODECO decomposition~\eqref{eq ODECO third moment}. This approach for computing the decomposition has been taken in the original PSA algorithm~\cite{Geng:2014}. A computationally faster version was presented as FastPSA in~\cite{Gao:2025}. 

Instead of extracting single vectors by deflation, we propose to use a simultaneous HOPM, which recovers all orthogonal components at the same time. Specifically, one starts from an initial orthogonal matrix 
\[
    \mathbf W^{(0)} = [\mathbf{w}_1^{(0)}, \dots, \mathbf{w}_n^{(0)}]
\]
and performs $n$ higher-order power steps simultaneously for all columns. Subsequently, one re-orthogonalizes the resulting matrix. The complete iteration reads:
\begin{align}
\label{eq PolarPSA contraction}
    \widetilde{\mathbf W}^{(\ell + 1)} &= \left[\cT^{(3)}_{\mathbf z} \cdot (\mathbf{I}, \mathbf{w}_1^{(\ell)}, \mathbf{w}_1^{(\ell)}), \dots, \cT^{(3)}_{\mathbf z} \cdot (\mathbf{I}, \mathbf{w}_n^{(\ell)}, \mathbf{w}_n^{(\ell)})\right],
    \\
\label{eq PolarPSA orthogonalization}
    \mathbf W^{(\ell + 1)} &= \mathrm{ortho}(\widetilde{\mathbf W}^{(\ell + 1)}).
\end{align}
Here ``ortho'' refers to an orthonormalization of the columns, for which in practice we take the polar factor, that is $\mathbf{W}^{(\ell + 1)} = \mathbf{U}^{(\ell + 1)}\mathbf{V}^{(\ell + 1)\transp}$, obtained from a singular value decomposition $\widetilde{\mathbf{W}}^{(\ell + 1)} = \mathbf{U}^{(\ell + 1)} \mathbf{S}^{(\ell + 1)} \mathbf{V}^{(\ell + 1)\transp}$. The polar factor yields the closest orthogonal matrix in terms of the Frobenius norm. We then call the iteration~\eqref{eq PolarPSA contraction}--\eqref{eq PolarPSA orthogonalization} the PolarPSA method.

A reasonable alternative would be using QR decomposition for re-orthogonalization, which, however, we found to perform worse in our experiments. A convergence analysis of the simultaneous HOPM using QR decomposition is given in~\cite{WangLu:2017}, for the version with deflation see~\cite{Anandkumar:2014}. The quadratic rate depends on the quotients of the ordered weighted projections $\abs{\gamma_j \mathbf{q}_j^\transp \mathbf{w}^{(0)}}$.

Let us emphasize that in light of~\eqref{eq contraction mean} an empirical version of~\eqref{eq PolarPSA contraction} requires only matrix products involving the data matrix and $\mathbf W^{(\ell)}$, no tensors need to be formed; see Eq.~\eqref{eq empirical PSA} below.

\subsection{Comparison with FastICA}
\label{subsection Comparison with FastICA}

For additional context we compare the proposed PolarPSA algorithm with the fourth cumulant based FastICA algorithm introduced in~\cite{ICA},  which is among the standard approaches for ICA. While our proposed third moment approach is naturally motivated by the CP decomposition of the moment tensor, FastICA is typically introduced from an optimization perspective. In short, for recovering a single component after whitening this method finds a direction $\mathbf{w}$ that maximizes the absolute kurtosis of the projection $\mathbf{w}^\transp \mathbf{z}$:
\begin{equation*}
    \max_{\norm{\mathbf{w}}=1}\abs{\operatorname{kurt(\mathbf{w}^\transp \mathbf{z})}} = \max_{\norm{\mathbf{w}}=1}\abs{\E[(\mathbf{w}^\transp \mathbf{z})^4]-3}.
\end{equation*}
This can be solved using an approximate Newton method~\cite{hyv:1999,ICA}. Exploiting the isotropy of the  whitened data $\mathbf{z}$, this leads to the fixed point iteration
\begin{equation}
\label{eq FastICA iterate}
    \widetilde{\mathbf{w}}^{(\ell + 1)} = \E[\mathbf{z}(\mathbf{w}^{(\ell)\transp} \mathbf{z})^3]-3\mathbf{w}^{(\ell)}, \qquad
    \mathbf{w}^{(\ell + 1)} = \frac{\widetilde{\mathbf{w}}^{(\ell + 1)}}{\norm{\widetilde{\mathbf{w}}^{(\ell + 1)}}}.
\end{equation}

However, the FastICA algorithm admits an alternative interpretation as a tensor power method, but for the fourth-order cumulant tensor instead of the third-order moment tensor. The fourth-order cumulant tensor $\mathcal{C}^{(4)}$ of \eqref{eq ICA} is defined entrywise as
\begin{equation}
\label{eq fourth cumulant entriwise}
    \mathcal{C}_{ijkl}^{(4)} = \cT^{(4)}_{ijkl} - \boldsymbol{\Sigma}_{ij} \boldsymbol{\Sigma}_{kl} - \boldsymbol{\Sigma}_{ik} \boldsymbol{\Sigma}_{jl} - \boldsymbol{\Sigma}_{il} \boldsymbol{\Sigma}_{jk},
\end{equation}
where $\cT^{(4)}$ and $\boldsymbol{\Sigma}$ denote the fourth moment tensor and second moment matrix of \eqref{eq ICA}, respectively. Notably, this tensor has a CP representation similar to the third moment decomposition in~\eqref{eq third moment}. Moreover, since whitening yields isotropic data, it can easily be shown that the fourth-order cumulant tensor $\mathcal{C}^{(4)}_{\mathbf z}$ of $\mathbf{z}$ admits the CP decomposition
\begin{equation}
\label{eq whitened cumulant tensor}
    \mathcal{C}^{(4)}_{\mathbf z} \coloneqq \sum_{j=1}^{n} \kappa_j \cdot \mathbf{q}_j^{\otimes 4}, \qquad \kappa_j \coloneqq \frac{\mu_4(\varepsilon_j)}{\mu_2(\varepsilon_j)^{2}} -3 \neq 0,
\end{equation}
with the same orthonormal vectors $\mathbf q_j$ as in~\eqref{eq ODECO third moment} and fourth moment $\mu_4(\varepsilon) \coloneqq \E [\varepsilon^4]$. Here, $\kappa_j$ is the fourth cumulant of the normalized source variable $\varepsilon_j / \mu_2(\varepsilon_j)^{1/2}$. In particular, $\mathcal{C}^{(4)}_{\mathbf z}$ is ODECO and applying one step of the higher-order power method with the vector $\mathbf{w}^{(\ell)}$ yields
\[
    \mathcal{C}^{(4)}_{\mathbf z} \cdot (\mathbf{I}, \mathbf{w}^{(\ell)}, \mathbf{w}^{(\ell)}, \mathbf{w}^{(\ell)}) = \sum_{j=1}^{n} \kappa_j \left( \mathbf{q}_j^\transp \mathbf{w}^{(\ell)} \right)^3 \mathbf{q}_j = \E[\mathbf{z}(\mathbf{w}^{(\ell)\transp} \mathbf{z})^3]-3\mathbf{w}^{(\ell)}, 
\]
which when combined with normalization exactly yields the fixed point iteration~\eqref{eq FastICA iterate}.

Similar to the PolarPSA method proposed here, the FastICA admits a simultaneous version, in which the fixed point iteration is applied to a set of orthonormal vectors combined with repeated re-orthogonalization. This exactly matches the simultaneous higher-order method for computing an ODECO decomposition~\eqref{eq whitened cumulant tensor} of the fourth-order cumulant tensor for the whitened data, recovering the same factor matrix~$\mathbf{Q}$ with components $\mathbf{q}_j$. The \emph{cubic} convergence rate will depend on the ratios of the ordered weighted projections $\abs{\kappa_j \mathbf{q}_j^\transp \mathbf{w}^{(0)}}$. If the re-orthogonalization step is realized using the polar decomposition, we recover the so-called FastICA with symmetric orthogonalization from~\cite[Table~8.4]{ICA}. The empirical version of FastICA operates directly on the data vectors and does not require to form the cumulant tensor explicitly, see~\eqref{eq empirical FastICA}.

\subsection{Recovery of LiNGAM}
\label{subsection recovery LiNGAM}

Both approaches, PSA and FastICA, can be regarded as general purpose algorithms for solving ICA problems with invertible mixing matrix. As such, they allow to recover the mixing matrix up to permutation and scaling only. For the third moment approach this is suggested by Theorem~\ref{thm uniqueness up to permutation}, but it holds for cumulant methods as well~\cite{Comon:1994,shimizu:2006}. In the LiNGAM model, however, the mixing matrix $\mathbf{A} = (\mathbf{I} - \mathbf{\Lambda})^{-1}$ has a very particular structure arising from a DAG which, in theory, allows to resolve the permutation and scaling ambiguity. A corresponding method is proposed in~\cite{shimizu:2006}, where the unique permutation is recovered by minimizing a diagonal cost. This can be formulated as a linear assignment problem. 

\begin{lemma}
\label{lemma unique perm}
    Let $\mathbf{\Lambda}$ be the weight matrix of a linear SEM~\eqref{eq SEM raw} with an underlying DAG structure. If $(\mathbf{I} - \mathbf{\Lambda})^{-1} \mathbf{Q}$ has non-zero diagonal entries for some permutation matrix $\mathbf{Q}$, then $\mathbf{Q} = \mathbf{I}$.
\end{lemma}
\begin{proof}
    Since the DAG with weight matrix $\mathbf{\Lambda}$ is isomorphic to some other DAG with a strictly lower triangular weight matrix $\bar{\mathbf{\Lambda}}$, we can write $\mathbf{\Lambda} = \bar{\mathbf{P}} \bar{\mathbf{\Lambda}} \bar{\mathbf{P}}^\transp$ for some permutation matrix $\bar{\mathbf{P}}$. Therefore,
    \begin{equation}
    \label{eq in proof unique perm}
        (\mathbf{I} - \mathbf{\Lambda})^{-1} \mathbf{Q} = (\mathbf{I} - \bar{\mathbf{P}} \bar{\mathbf{\Lambda}} \bar{\mathbf{P}}^\transp)^{-1} \mathbf{Q} = \bar{\mathbf{P}} (\mathbf{I} - \bar{\mathbf{\Lambda}})^{-1} \bar{\mathbf{P}}^\transp \mathbf{Q}.
    \end{equation}
    By assumption, the diagonal entries $d_1, \dots, d_n$ of this matrix are non-zero. Let $\mathbf{r}^1,\dots,\mathbf{r}^n$ denote the rows of the (lower triangular) matrix $(\mathbf{I} - \bar{\mathbf{\Lambda}})^{-1}$ with $\mathbf{r}^j = (r_1^j, \dots, r_j^j, 0, \dots, 0)$ and $r_j^j = 1$. Then, by~\eqref{eq in proof unique perm}, it holds
    \[
        d_j = (r_1^{\pi(j)}, \dots, r_{\pi(j)}^{\pi(j)}, 0, \dots, 0) \cdot \mathbf{e}_{\sigma(j)}
    \]
    for some permutations $\pi$ and $\sigma$ of $(1,\dots,n)$ associated to $\bar{\mathbf{P}}^\transp$ and $\bar{\mathbf{P}}^\transp \mathbf{Q}$, respectively, and unit vector $\mathbf{e}_{\sigma(j)}$. Hence, $d_j \neq 0$ implies $\sigma(j) \leq \pi(j)$ for all $j=1,\dots,n$ and therefore $\sigma = \pi$. Since $\bar{\mathbf{P}}^\transp$ and $\bar{\mathbf{P}}^\transp \mathbf{Q}$ coincide, it follows $\mathbf{Q} = \mathbf{I}$ as claimed.
\end{proof}

Based on Lemma~\ref{lemma unique perm}, which is similar to~\cite[Lemma~1]{shimizu:2006}, the following theorem states the uniqueness of the correct permutation and scaling of the mixing matrix for LiNGAM.

\begin{theorem}
\label{thm recoverabilty of weight matrix}
    Let $\mathbf{B} = (\mathbf{I} - \mathbf{\Lambda})^{-1}\mathbf{D}_3\mathbf{P}$ as in~\eqref{eq factor third moment}. Let $\hat{\mathbf{P}}$ be a permutation matrix and $\hat{\mathbf{D}}$ a diagonal matrix such that $\mathbf{B} \hat{\mathbf{P}} \hat{\mathbf{D}}$ has ones on the diagonal, then it necessarily holds that $\hat{\mathbf{P}} = \mathbf{P}^\transp$ and $\hat{\mathbf{D}} = \mathbf{D}_3^{-1}$. In particular, $\mathbf{B} \hat{\mathbf{P}} \hat{\mathbf{D}} = (\mathbf{I} - \mathbf{\Lambda})^{-1}$.
\end{theorem}
\begin{proof}
    Let $\mathbf{Q} = \mathbf{P} \hat{\mathbf{P}}$ which is also a permutation matrix. One directly verifies
    \[
        \mathbf{B} \hat{\mathbf{P}} \hat{\mathbf{D}} = (\mathbf{I} - \mathbf{\Lambda})^{-1} \mathbf{Q} \mathbf{Q}^\transp \mathbf{D}_3 \mathbf{Q} \hat{\mathbf{D}}.
    \]
    Observe that $\mathbf{Q}^\transp \mathbf{D}_3 \mathbf{Q} \hat{\mathbf{D}}$ is a non-singular diagonal matrix. Therefore, since $\mathbf{B} \hat{\mathbf{P}} \hat{\mathbf{D}}$ has non-zero diagonal entries by assumption, Lemma~\ref{lemma unique perm} immediately yields $\mathbf{Q} = \mathbf{I}$, that is, $\hat{\mathbf{P}} = \mathbf{P}^\transp$. Consequently, the expression above simplifies to
    \[
        \mathbf{B} \hat{\mathbf{P}} \hat{\mathbf{D}} = (\mathbf{I} - \mathbf{\Lambda})^{-1} \mathbf{D}_3 \hat{\mathbf{D}}.
    \]
    By assumption, the diagonal entries of this matrix are equal to one. Since the diagonal entries of $(\mathbf{I} - \mathbf{\Lambda})^{-1}$ are equal to one, it follows that $\hat{\mathbf{D}} = \mathbf{D}_3^{-1}$.
\end{proof}

A possible approach to find the unique permutation in Theorem~\ref{thm recoverabilty of weight matrix} algorithmically was proposed in~\cite{shimizu:2006}. Given the factor matrix $\mathbf{B}$, the idea is to minimize the cost function $\sum_{j=1}^{n} \tfrac{1}{\abs{\mathbf{B}^{-1}_{\sigma(j)j}}}$ over all permutations $\sigma$ of $(1, \dots, n)$, where $\mathbf{B}^{-1} = \mathbf{P}^{\transp} \mathbf{D}_3^{-1} (\mathbf{I} - \mathbf{\Lambda})$. Instead of searching over all permutations, the minimization problem can be formulated as a linear assignment problem, which is equivalent to seeking a minimum cost perfect matching on the (weighted) bipartite graph. The two vertex sets correspond to the rows and columns of $\mathbf{B}^{-1}$, where each edge $(i,j)$ has the cost $1 / \abs{\mathbf{B}^{-1}_{ij}}$, see~\cite[Section~5.1]{shimizu:2006} for details. The problem can be solved using the \verb|matchpairs| function in MATLAB, which is based on~\cite{Duff:2001} and has worst case time complexity $O(n^3 \log n)$ for dense matrices. Once the permutation is found, the remaining scaling ambiguity is resolved by normalizing the diagonal entries of the permuted matrix to one.

To conclude this whole section, the presented analysis establishes that the initial model~\eqref{eq SEM raw} is uniquely identifiable in the theoretical setting. In the next section, we turn the focus to the finite sample setting and present practical numerical methods based on empirical approximations of moments from the observed data.

\section{Empirical method}
\label{section empirical method}

We now consider the estimation of the mixing matrix~\eqref{eq mixing matrix} from a finite set of $m$ \emph{observations} $\mathbf{x}^{(1)}, \ldots, \mathbf{x}^{(m)} \in \mathbb R^{n}$ where we assume that each $\mathbf{x}^{(i)} = [X_1^{(i)}, \ldots, X_n^{(i)}]^\transp$ is drawn independently and identically distributed according to the linear model~\eqref{eq ICA}. The main idea is to apply the recovery procedure from Section~\ref{section identification} to the \emph{empirical third-order moment tensor}
\begin{equation*}
    \widehat{\cT}^{(3)} \coloneqq \frac{1}{m}\sum_{i=1}^m \mathbf{x}^{(i)} \otimes \mathbf{x}^{(i)} \otimes \mathbf{x}^{(i)}
\end{equation*}
of the given observations. Below we provide the actual practical algorithm as well as error estimates between the empirical and true third-order moment tensor, which directly affect the accuracy of the recovered tensor decomposition and mixing matrix.

\subsection{Practical algorithm}

We arrange the observations in a data matrix $\mathbf{X} = [ \mathbf{x}^{(1)} , \dots , \mathbf{x}^{(m)} ] \in \R^{n\times m}$. Throughout this work, we assume that $m>n$. The first step is whitening the data. The empirical covariance matrix is $\widehat{\boldsymbol{\Sigma}} \coloneqq \frac{1}{m}\sum_{i=1}^m \mathbf{x}^{(i)} \otimes \mathbf{x}^{(i)} = \frac{1}{m} \mathbf X \mathbf X^\transp$. From this we compute the data matrix $\mathbf{Z} = \widehat{\mathbf{C}}^{-1} \mathbf X$ of the whitened samples $\mathbf{z}^{(i)} \coloneqq \widehat{\mathbf{C}}^{-1}\mathbf{x}^{(i)}$ using a Cholesky-type decomposition $\widehat{\boldsymbol{\Sigma}} = \widehat{\mathbf{C}}\widehat{\mathbf{C}}^\transp$, cf.~\eqref{eq whitening}. In other words, the whitening transformation is also derived from the empirical data. 

We then apply the simultaneous HOPM for computing an ODECO \emph{approximation} to the empirical third-order moment tensor $\widehat{\cT}^{(3)}_z \coloneqq \tfrac{1}{m}\sum_{i=1}^m \mathbf{z}^{(i)} \otimes \mathbf{z}^{(i)} \otimes \mathbf{z}^{(i)}$ of the whitened data (which in general is not exactly ODECO). This is done implicitly, that is, without forming the tensor. Indeed, multiplying a single vector $\mathbf w$ from two sides to $\widehat{\cT}^{(3)}_z$ gives
\[
\widehat{\cT}^{(3)}_z \cdot (\mathbf I, \mathbf w, \mathbf w) = \frac{1}{m} \sum_{i=1}^m \mathbf z^{(i)} (\mathbf w^\transp \mathbf z^{(i)})^2,
\]
which is hence an empirical version of~\eqref{eq contraction mean}. Doing this simultaneously with $n$ vectors (the columns of a matrix $\mathbf W$), results in a new matrix
\begin{equation}
\label{eq empirical PSA}
\widetilde{\mathbf{W}} = \frac{1}{m} \mathbf{Z} \left[ (\mathbf{W}^\transp \mathbf{Z})^{\circ 2}
\right]^\transp,
\end{equation}
where ${}^{\circ 2}$ denotes the element-wise squaring of the matrix (Hadamard product with itself). Afterwards, the columns are orthogonalized using the polar factor and the process is repeated until convergence. The limit (fixed point) of the simultaneous HOPM yields an approximation for the mixing matrix of the whitened observables up to column scaling and permutation.

Correspondingly, after un-whitening we extract an approximation $\widehat{\mathbf B}$ of the original mixing matrix with permuted and scaled columns and it remains to find the correct permutation and scaling. For LiNGAM data this can be achieved based on the optimization idea described at the end of Section~\ref{subsection recovery LiNGAM}. Since in the empirical case, the recovered matrix $\mathbf B$ is not exactly of the DAG type $(\mathbf I - \boldsymbol{\Lambda})^{-1}$, finding the right permutation may become a heuristic and requires solving the minimal cost perfect matching problem, see Section~\ref{sec application to LiNGAM}.

\begin{algorithm}[t]
\caption{Empirical PolarPSA for LiNGAM}
\label{algo}
\begin{algorithmic}[1]
    \Require Sample data matrix $\mathbf{X} = [ \mathbf{x}^{(1)} , \dots , \mathbf{x}^{(m)} ] \in \R^{n\times m}$; number of iterations $N_{\max}$ 
    \Ensure Estimated weight matrix $\widehat{\mathbf{\Lambda}}$
    \vspace{0.5em}

    \State Center the data to obtain centered data matrix $\widehat{ \mathbf X}$.
    
    \State $\widehat{\boldsymbol{\Sigma}} = \frac{1}{m}\widehat{ \mathbf X}\widehat{ \mathbf X}^\transp = \widehat{\mathbf{C}}\widehat{\mathbf{C}}^\transp$\label{line1}
    
    \State $\mathbf{Z} = \widehat{\mathbf{C}}^{-1}\widehat{ \mathbf X}$ 
    \Comment{Empirical whitening} 
    
    \State Initialize $\mathbf{W}^{(0)} \in  \R^{n \times n} \quad \text{with} \quad \mathbf{W}^{(0)} \mathbf{W}^{(0)\transp} = \mathbf{I}$

    \For{$\ell=0,\dots,N_{\max} - 1$}
    \Comment{Power method}
        \State $\widetilde{\mathbf W}^{(\ell + 1)} = \tfrac{1}{m} \mathbf{Z} \left[ (\mathbf W^{(\ell)\transp} \mathbf{Z})^{\circ 2} 
        \right]^\transp$

        \State $\mathbf W^{(\ell + 1)} = \mathbf{U}\mathbf{V}^\transp$ \quad where \quad $\mathbf{U}\mathbf{S}\mathbf{V}^\transp = \mathrm{svd}(\widetilde{\mathbf W}^{(\ell + 1)})$
        \Comment{Polar factor}

    \EndFor

    \State $\widehat{\mathbf{B}} = \widehat{\mathbf{C}}\mathbf{W}^{N_{\max}}$\label{line11}
    \Comment{Inverse whitening}

    \State Find row permutation $\sigma$ that minimizes $\sum_{j=1}^{n} \frac{1}{\abs{\widehat{\mathbf{B}}^{-1}_{\sigma(j)j}}}$
    \label{line12}
  
    \State Scale the rows of $\mathbf{P}_{\sigma} \widehat{\mathbf{B}}^{-1}$ to unit diagonal to obtain $\mathbf I - \widehat{\mathbf{\Lambda}}$
    \label{line14}
\end{algorithmic} 
\end{algorithm}

The overall empirical algorithm will be called Empirical PolarPSA for LiNGAM and is shown as Algorithm~\ref{algo}. Its runtime can be estimated as $O(N_{\max} m n^2)$, where $N_{\max}$ is the number of iterations in the ODECO subspace power method.

For completeness, we note that in comparison to the proposed method, the fourth cumulant based FastICA admits a similar implementation, with an update rule
\begin{equation}
\label{eq empirical FastICA}
    \widetilde{\mathbf W}^{(\ell + 1)} = \frac{1}{m} \mathbf{Z} \left[ (\mathbf{W}^{(\ell)\transp} \mathbf{Z})^{\circ 3} \right]^\transp - 3 \mathbf{W}^{(\ell)}
\end{equation}
being the main difference. This method has the same asymptotic computational cost.

\subsection{Statistical error bounds of moment and cumulant tensors}
\label{sec statistical error bounds}

The estimation method for ICA in general, and LiNGAM in particular, is based on the empirical approximation of moments. We present here some rather straightforward error estimates for the third-order moment tensor and the fourth-order cumulant tensors demonstrating the expected $m^{-1/2}$ behavior with respect to the number of samples $m$. These estimates depend on the underlying mixing matrix as well as certain moments of the sources $\varepsilon_j$, $j=1,\dots,n$. As we discuss below, this can provide some indication on whether a third moment or a fourth cumulant approach can be expected to provide better results for ICA. Indeed, the accuracy with which the true moment or cumulant tensors are approximated directly affects how well CP decompositions and hence the mixing matrix can be recovered. This in turn influences the success of the permutation procedure. However, as the investigation of the induced errors of CP factors quickly becomes technical, and given that we observed the statistical error to be dominating the overall recovery success, we will not investigate the influence on the approximate tensor decomposition in more detail, but restrict ourselves with the errors for the tensors themselves.

\begin{lemma}
\label{lemma empirical tensor convergence rate}
    Assume that the independent source variables in the linear mixing model~\eqref{eq ICA} satisfy $\E\ek{\varepsilon_j^6} < \infty$ for $j=1,\dots,n$. Then
    \[
        \E\left[ \norm{\widehat{\mathcal{T}}^{(3)} - \mathcal{T}^{(3)}}_F \right] \leq \frac{\sigma_{\max}(\mathbf{A})^3}{{m}^{1/2}} \left(\sum_{j,k,l = 1}^n \Var\left[\varepsilon_j \varepsilon_k \varepsilon_l\right]\right)^{1/2}.
    \]
    Moreover, for any $1 > \delta > 0$, with probability at least $1 - \delta$, 
    \[
        \norm{\widehat{\mathcal{T}}^{(3)} - \mathcal{T}^{(3)}}_F \leq \frac{\sigma_{\max}(\mathbf{A})^3}{\left( m \delta \right)^{1/2}} \left(\sum_{j,k,l = 1}^n \Var\left[\varepsilon_j \varepsilon_k \varepsilon_l\right]\right)^{1/2}.
    \]
\end{lemma}
\begin{proof}
    Consider the source vectors $\boldsymbol{\varepsilon}^{(1)},\dots,\boldsymbol{\varepsilon}^{(m)}$ underlying the observed samples $\mathbf{x}^{(1)},\dots,\mathbf{x}^{(m)}$, that is, $\mathbf{x}^{(i)} = \mathbf{A} \boldsymbol{\varepsilon}^{(i)}$. We first define the theoretical and empirical third-order moment tensors for the source vectors
    \[
        \mathcal{S}^{(3)} = \E\ek{\boldsymbol{\varepsilon}^{\otimes 3}}, \qquad \widehat{\mathcal{S}}^{(3)} = \frac{1}{m}\sum_{i=1}^m \boldsymbol{\varepsilon}^{(i) \otimes 3}.
    \]
    Because $\boldsymbol{\varepsilon}^{(1)}, \ldots, \boldsymbol{\varepsilon}^{(m)}$ are i.i.d.~samples, we obtain
    \[
        \E\left[ \norm{\widehat{\mathcal{S}}^{(3)} - \mathcal{S}^{(3)}}_F^2 \right] = \E\left[ \sum_{j,k,l = 1}^n\left({\widehat{\mathcal{S}}^{(3)}_{jkl} - \mathcal{S}^{(3)}_{jkl}}\right)^2 \right] = \frac{\sum_{j,k,l = 1}^n \Var\left[\varepsilon_j \varepsilon_k \varepsilon_l\right]}{m}.
    \]
    Since $\widehat{\mathcal{T}}^{(3)} - \mathcal{T}^{(3)} = (\widehat{\mathcal{S}}^{(3)} - \mathcal{S}^{(3)}) \cdot (\mathbf{A}, \mathbf{A}, \mathbf{A})$, the submultiplicativity of the Frobenius norm gives us
    \[
        \norm{\widehat{\mathcal{T}}^{(3)} - \mathcal{T}^{(3)}}_F \leq \sigma_{\max}(\mathbf{A})^3 \norm{\widehat{\mathcal{S}}^{(3)} - \mathcal{S}^{(3)}}_F.
    \]
    Further applying Jensen's inequality hence yields the first assertion. By assumption, $\Var\left[ \varepsilon_j \varepsilon_k \varepsilon_l \right]$ is finite. Therefore, by Markov's inequality~\cite[Proposition~1.6.2]{Vershynin:2026}, for every $\eta > 0$, the probability that $\norm{\widehat{\mathcal{T}}^{(3)} - \mathcal{T}^{(3)}}_F  \geq \eta$ can be bounded from above by
    \begin{equation*}
        \dfrac{\E\left[ \norm{\widehat{\mathcal{T}}^{(3)} - \mathcal{T}^{(3)}}_F^2 \right]}{\eta^2} \leq \sigma_{\max}(\mathbf{A})^6 \frac{\sum_{j,k,l = 1}^n \Var\left[\varepsilon_j \varepsilon_k \varepsilon_l\right]}{m \eta^2}.
    \end{equation*}
    Choosing $\eta = \frac{\sigma_{\max}(\mathbf{A})^3}{\left( m \delta \right)^{1/2}} \left(\sum_{j,k,l = 1}^n \Var\left[\varepsilon_j \varepsilon_k \varepsilon_l\right] \right)^{1/2}$ yields the second assertion.
\end{proof}

Let us state the above error estimate in terms of moments $\mu_q(\varepsilon) \coloneqq \E [\varepsilon^q]$ of the sources $\varepsilon_j$. Indeed, it holds that
\begin{equation}
\label{eq variance alternative}
    \sum_{j,k,l = 1}^n \Var\left[\varepsilon_j \varepsilon_k \varepsilon_l\right] = \sum_{j=1}^n \mu_6(\varepsilon_j) - \sum_{j=1}^n \mu_3(\varepsilon_j)^2 + 3 \sum_{j \neq k} \mu_4(\varepsilon_j) \mu_2(\varepsilon_k) + \!\!\! \sum_{\substack{j,k,l=1 \\ \text{pairwise distinct}}}^n \!\!\! \mu_2(\varepsilon_j) \mu_2(\varepsilon_k) \mu_2(\varepsilon_l).
\end{equation}
This indicates that when keeping all even moments ``fixed'', larger (in modulus) third moments $\mu_3(\varepsilon_j)$ lead to a better error estimate for the empirical $\widehat{\mathcal{T}}^{(3)}$.

Since we are interested in a comparison between the skewness and the fourth cumulant based methods, we next apply a similar reasoning for the approximation error of the empirical fourth-order cumulant tensor
\begin{equation}
\label{eq empirical fourth cumulant}
    \widehat{\mathcal{C}}^{(4)}_{ijkl} \coloneqq \widehat{\cT}^{(4)}_{ijkl} - \widehat{\boldsymbol{\Sigma}}_{ij} \widehat{\boldsymbol{\Sigma}}_{kl} - \widehat{\boldsymbol{\Sigma}}_{ik} \widehat{\boldsymbol{\Sigma}}_{jl} - \widehat{\boldsymbol{\Sigma}}_{il} \widehat{\boldsymbol{\Sigma}}_{jk},
\end{equation}
where 
\[
    \widehat{\cT}^{(4)} \coloneqq \frac{1}{m}\sum_{i=1}^m \mathbf{x}^{(i)} \otimes \mathbf{x}^{(i)} \otimes \mathbf{x}^{(i)} \otimes \mathbf{x}^{(i)} \quad\text{and} \quad \widehat{\boldsymbol{\Sigma}} \coloneqq \frac{1}{m}\sum_{i=1}^m \mathbf{x}^{(i)} \otimes \mathbf{x}^{(i)}
\]    
are the empirical fourth moment tensor and covariance matrix, respectively.

\begin{lemma}
\label{lemma empirical cumulant tensor convergence rate}
    Assume that the independent source variables in the linear mixing model~\eqref{eq ICA} satisfy $\E \ek{\varepsilon_j^8} < \infty$ for $j=1,\dots,n$. Then
    \begin{equation*}
        \E \left[ \norm{\widehat{\mathcal{C}}^{(4)} - \mathcal{C}^{(4)}}_F \right] \leq \frac{\sigma_{\max}(\mathbf{A})^4}{m^{1/2}} \Bigl( B + \dfrac{1}{m^{1/2}} C \Bigr),
    \end{equation*}
    where 
    \[
        B = \left(\sum_{i,j,k,l = 1}^n \Var \left[ \varepsilon_i \varepsilon_j \varepsilon_k \varepsilon_l \right]\right)^{1/2} + 6 \left(\sum_{i=1}^n \mu_2(\varepsilon_i)^2 \sum_{i,j = 1}^n \Var \left[ \varepsilon_i \varepsilon_j \right]\right)^{1/2} \quad \!\!\! \text{and} \quad
        C = 3 \sum_{i,j = 1}^n \Var \left[ \varepsilon_i \varepsilon_j \right].
    \]
    Moreover, for any $1 > \delta > 0$, with probability at least $1 - \delta$, 
    \begin{equation}\label{eq empirical estimate cumulant}
        \norm{\widehat{\mathcal{C}}^{(4)} - \mathcal{C}^{(4)}}_F \leq \frac{\sigma_{\max}(\mathbf{A})^4}{\left(m \delta\right)^{1/2}}\Bigl( B + \dfrac{1}{m^{1/2}} \tilde{C} \Bigr),
    \end{equation}
    where
    \[
        \tilde{C} = 3 \sum_{i,j = 1}^n\left(3 \E \left[ \left( \varepsilon_i \varepsilon_j - \E \left[ \varepsilon_i \varepsilon_j \right] \right)^4 \right]\right)^{1/2}.
    \]
\end{lemma}

\begin{proof}   
    Consider the source vectors $\boldsymbol{\varepsilon}^{(1)},\dots,\boldsymbol{\varepsilon}^{(m)}$ underlying the observed samples $\mathbf{x}^{(1)},\dots,\mathbf{x}^{(m)}$, that is, $\mathbf{x}^{(i)} = \mathbf{A} \boldsymbol{\varepsilon}^{(i)}$. We first define
    \[
        \mathbf{M} := \widehat{\boldsymbol{\Sigma}}^{\varepsilon} - \boldsymbol{\Sigma}^{\varepsilon} \qquad \text{and} \qquad \mathcal{M}^{(4)} := \widehat{\mathcal{S}}^{(4)} - \mathcal{S}^{(4)},
    \]
    where 
    \[
        \boldsymbol{\Sigma}^{\varepsilon} = \E\ek{\boldsymbol{\varepsilon}^{\otimes 2}}, \qquad \widehat{\boldsymbol{\Sigma}}^{\varepsilon} = \frac{1}{m}\sum_{i=1}^m {\boldsymbol{\varepsilon}^{(i)}}^{\otimes 2}, \qquad \mathcal{S}^{(4)} = \E\ek{\boldsymbol{\varepsilon}^{\otimes 4}}, \qquad \widehat{\mathcal{S}}^{(4)} = \frac{1}{m}\sum_{i=1}^m {\boldsymbol{\varepsilon}^{(i)}}^{\otimes 4}.
    \]
    The fourth-order cumulant tensor $\mathcal{C}^{(4)}_{\boldsymbol{\varepsilon}}$ and the empirical version $\widehat{\mathcal{C}}^{(4)}_{\boldsymbol{\varepsilon}}$ for the sources are defined according to~\eqref{eq fourth cumulant entriwise} and~\eqref{eq empirical fourth cumulant}, respectively, but with $\boldsymbol{\varepsilon}$ instead of~$\mathbf{x}$. Observe that
    \begin{equation}
    \label{eq proof cumulant error tensor}
        \left( \widehat{\mathcal{C}}^{(4)}_{\boldsymbol{\varepsilon}} - \mathcal{C}^{(4)}_{\boldsymbol{\varepsilon}} \right)_{ijkl} = \mathcal{M}_{ijkl}^{(4)} 
         -\left(
        \widehat{\boldsymbol{\Sigma}}^{\varepsilon}_{ij} \widehat{\boldsymbol{\Sigma}}^{\varepsilon}_{kl} - \boldsymbol{\Sigma}^{\varepsilon}_{ij} \boldsymbol{\Sigma}^{\varepsilon}_{kl}\right)
        -\left(
        \widehat{\boldsymbol{\Sigma}}^{\varepsilon}_{ik} \widehat{\boldsymbol{\Sigma}}^{\varepsilon}_{jl} - \boldsymbol{\Sigma}^{\varepsilon}_{ik} \boldsymbol{\Sigma}^{\varepsilon}_{jl}\right)
        -\left(
        \widehat{\boldsymbol{\Sigma}}^{\varepsilon}_{il} \widehat{\boldsymbol{\Sigma}}^{\varepsilon}_{jk} - \boldsymbol{\Sigma}^{\varepsilon}_{il} \boldsymbol{\Sigma}^{\varepsilon}_{jk}\right).
    \end{equation}
    With $\widehat{\boldsymbol{\Sigma}}^{\varepsilon} = \boldsymbol{\Sigma}^{\varepsilon} + \mathbf{M}$, we can write
    \begin{equation}
    \label{eq proof cumulant estimation}
        \left( \widehat{\boldsymbol{\Sigma}}^{\varepsilon}_{ij} \widehat{\boldsymbol{\Sigma}}^{\varepsilon}_{kl} - \boldsymbol{\Sigma}^{\varepsilon}_{ij} \boldsymbol{\Sigma}^{\varepsilon}_{kl}\right)
        = \mathbf{M}_{ij} \mathbf{M}_{kl} + \boldsymbol{\Sigma}^{\varepsilon}_{ij} \mathbf{M}_{kl} + \mathbf{M}_{ij} \boldsymbol{\Sigma}^{\varepsilon}_{kl}.
    \end{equation}
    The two remaining terms can be derived similarly by permuting the indices of~\eqref{eq proof cumulant estimation}. Substituting these expressions in~\eqref{eq proof cumulant error tensor} and applying the triangle inequality gives
    \begin{equation}
    \label{eq proof cumulant estimation norm}
        \norm{\widehat{\mathcal{C}}^{(4)}_{\boldsymbol{\varepsilon}} - \mathcal{C}^{(4)}_{\boldsymbol{\varepsilon}}}_F
        \leq \norm{\mathcal{M}^{(4)}}_F + 6 \norm{\mathbf{M}}_F \norm{\boldsymbol{\Sigma}^{\varepsilon}}_F + 3 \norm{\mathbf{M}}^2_F.
    \end{equation}
    Because $\boldsymbol{\varepsilon}^{(1)}, \ldots, \boldsymbol{\varepsilon}^{(m)}$ are i.i.d.~samples, we obtain
    \begin{equation}
    \label{eq proof cumulant expected values}
        \E\left[ \norm{\mathcal{M}^{(4)}}_F^2 \right] = \frac{\sum_{i,j,k,l = 1}^n \Var\left[\varepsilon_i \varepsilon_j \varepsilon_k \varepsilon_l\right]}{m} \qquad \text{and} \qquad
        \E\left[ \norm{\mathbf{M}}_F^2 \right] = \frac{\sum_{i,j = 1}^n \Var\left[\varepsilon_i \varepsilon_j \right]}{m}.
    \end{equation}
    Since $\widehat{\mathcal{C}}^{(4)} - \mathcal{C}^{(4)} = (\widehat{\mathcal{C}}^{(4)}_{\boldsymbol{\varepsilon}} - \mathcal{C}^{(4)}_{\boldsymbol{\varepsilon}}) \cdot (\mathbf{A}, \mathbf{A}, \mathbf{A}, \mathbf{A})$, the submultiplicativity of the Frobenius norm gives us
    \begin{equation}
    \label{eq proof cumulant submultiplicativity}
        \norm{\widehat{\mathcal{C}}^{(4)} - \mathcal{C}^{(4)}}_F \leq \sigma_{\max}(\mathbf{A})^4 \norm{\widehat{\mathcal{C}}^{(4)}_{\boldsymbol{\varepsilon}} - \mathcal{C}^{(4)}_{\boldsymbol{\varepsilon}}}_F.
    \end{equation}
    Combining~\eqref{eq proof cumulant estimation norm} and~\eqref{eq proof cumulant submultiplicativity} and applying Jensen's inequality on~\eqref{eq proof cumulant expected values} yields the first assertion. For the second assertion, we apply Minkowski's inequality on~\eqref{eq proof cumulant estimation norm} to obtain
    \[
        \left(\E \left[ \norm{\widehat{\mathcal{C}}_{\boldsymbol{\varepsilon}}^{(4)} - \mathcal{C}_{\boldsymbol{\varepsilon}}^{(4)}}_F^2 \right]\right)^{1/2} \leq \dfrac{B}{m^{1/2}} +  3 \left(\E \left[ \norm{\mathbf{M}}^4_F \right]\right)^{1/2}.
    \]
    To bound the fourth moment of the Frobenius norm of $\mathbf{M}$, let $Z_{(k)} \coloneqq \varepsilon_i^{(k)} \varepsilon_j^{(k)} - \E \left[ \varepsilon_i \varepsilon_j \right]$ for fixed $i,j \in \{ 1, \dots, n \}$. By Minkowski's inequality, the fact that $Z_{(k)}$ are centered, independent, and identically distributed variables and the Cauchy--Schwarz inequality, we obtain
    \begin{equation*}
    \begin{split}
        \left( \E \left[ \norm{\mathbf{M}}^4_F \right] \right)^{{1/2}} &\leq \sum_{i,j=1}^n \left( \dfrac{1}{m^4} \E \left[ \left( \sum_{k=1}^m Z_{(k)} \right)^4 \right] \right)^{{1/2}} \!\! = \sum_{i,j=1}^n \left( \dfrac{1}{m^4} \sum_{r,s,t,u = 1}^m \E \left[ Z_{(r)} Z_{(s)} Z_{(t)} Z_{(u)} \right] \right)^{{1/2}} \\
        &\leq \sum_{i,j=1}^n \left( \dfrac{3}{m^4} \sum_{k,l = 1}^m \E \left[ Z_{(k)}^2 Z_{(l)}^2 \right]\right)^{{1/2}} \leq \sum_{i,j=1}^n \left( \dfrac{3}{m^2} \E \left[ Z_{(1)}^4 \right] \right)^{{1/2}} \\
        &= \dfrac{1}{m} \sum_{i,j=1}^n \left( 3 \E \left[ \left( \varepsilon_i \varepsilon_j - \E \left[ \varepsilon_i \varepsilon_j \right] \right)^4 \right] \right)^{{1/2}}.
    \end{split} 
    \end{equation*}
    As in the proof of Lemma~\ref{lemma empirical tensor convergence rate}, the second assertion follows by applying Markov's inequality.
\end{proof}

We can now derive dependencies of the error estimate on the moments similar to~\eqref{eq variance alternative}. It follows from the independence and the zero mean assumption on the sources that
\begin{equation*}
\begin{split}
    \sum_{i,j,k,l = 1}^n \Var\left[ \varepsilon_i \varepsilon_j \varepsilon_k \varepsilon_l\right] = &\sum_{j=1}^n \mu_8(\varepsilon_j)  - \sum_{j=1}^n \mu_4(\varepsilon_j)^2 + 4 \sum_{i \neq j} \mu_6(\varepsilon_i) \mu_2(\varepsilon_j) \\
    &+ 3 \sum_{i \neq j} \mu_4(\varepsilon_i) \mu_4(\varepsilon_j) - 3 \sum_{i \neq j} \mu_2(\varepsilon_i)^2 \mu_2(\varepsilon_j)^2 \\
    &+ 6 \!\!\!\!\!\! \sum_{\substack{j,k,l=1 \\ \text{pairwise distinct}}}^n \!\!\!\!\!\! \mu_4(\varepsilon_j) \mu_2(\varepsilon_k) \mu_2(\varepsilon_l) + \!\!\!\!\!\! \sum_{\substack{i,j,k,l=1 \\ \text{pairwise distinct}}}^n \!\!\!\!\!\! \mu_2(\varepsilon_i) \mu_2(\varepsilon_j) \mu_2(\varepsilon_k) \mu_2(\varepsilon_l),
\end{split}
\end{equation*}
and likewise
\begin{equation*}
    \sum_{i,j = 1}^n \Var\left[ \varepsilon_i \varepsilon_j \right] = \sum_{j=1}^n \mu_4(\varepsilon_j) - \sum_{j=1}^n \mu_2(\varepsilon_j)^2 + \sum_{i \neq j} \mu_2(\varepsilon_i) \mu_2(\varepsilon_j).
\end{equation*}
While using these expressions in~\eqref{eq empirical estimate cumulant} results in rather complex dependencies of the empirical error of the cumulant tensor on the moments, one particular observation can be made: the error bound for cumulants solely depends on even moments up to order eight, but not on the third moments. Therefore, as an intuitive conclusion, increasing only the skewness of the source vectors, will improve the error bound for the empirical third-order moment tensor (as noted above), but not the bound for the cumulant tensor. This observation suggests that for sufficiently large absolute skewness, third moment based methods (e.g.~PolarPSA) may yield more accurate ICA solutions than fourth cumulant based methods (e.g.~FastICA). This intuition is in line with some of our numerical experiments, see Section~\ref{sec experiment empirical error}.

Finally, the estimates in Lemmas~\ref{lemma empirical tensor convergence rate} and~\ref{lemma empirical cumulant tensor convergence rate} also yield bounds for the relative errors. Indeed, using $\norm{\mathcal{T}^{(3)}}_F \geq \sigma_{\min}(\mathbf{A})^3 \left(\sum_{i=1}^n \mu_3(\varepsilon_i)^2\right)^{1/2}$ and $\norm{\mathcal{C}^{(4)}}_F \geq \sigma_{\min}(\mathbf{A})^4 \left(\sum_{i=1}^n \kappa(\varepsilon_i)^2\right)^{1/2}$ where $\kappa_4(\varepsilon_i) = \mu_4(\varepsilon_i) - 3 \mu_2(\varepsilon_i)^2$denotes the fourth cumulant of $\varepsilon_i$, we obtain
\[
    \E\left[ \frac{\norm{\widehat{\mathcal{T}}^{(3)} - \mathcal{T}^{(3)}}_F}{\norm{\mathcal{T}^{(3)}}_F} \right] \leq \frac{\kappa(\mathbf{A})^3}{m^{1/2}} \left(\frac{\sum_{j,k,l = 1}^n \Var\left[\varepsilon_j \varepsilon_k \varepsilon_l\right]}{\sum_{i=1}^n \mu_3(\varepsilon_i)^2}\right)^{1/2},
\]
and
\[
    \E \left[ \frac{\norm{\widehat{\mathcal{C}}^{(4)} - \mathcal{C}^{(4)}}_F}{\norm{\mathcal{C}^{(4)}}_F} \right] \leq  \dfrac{\kappa(\mathbf{A})^4}{m^{1/2}} \left(\frac{B}{\left(\sum_{i=1}^n \kappa_4(\varepsilon_i)^2\right)^{1/2}} + \dfrac{1}{m^{1/2}} \frac{C}{\left(\sum_{i=1}^n \kappa_4(\varepsilon_i)^2\right)^{1/2}}\right),
\]
where $\kappa(\mathbf A)$ denotes the spectral condition number of $\mathbf A$. While we do not know whether these estimates for the relative error are sharp in a worst case sense, we found them overly pessimistic in our experiments, where the dependence on the conditioning of $\mathbf{A}$ appeared to be much weaker.

\section{Numerical experiments}
\label{section numerical experiments}

We present results of numerical experiments for testing the proposed empirical PolarPSA method for LiNGAM recovery (Algorithm~\ref{algo}) and investigate the influence of several model and sampling parameters. Since the focus of this paper is to consider skewness based methods as an alternative to fourth cumulant based ones, we restrict the experiments to synthetically generated data. This allows us to analyze the reconstruction accuracy under more controlled conditions. We consider two different experiments. In the first we compare the proposed PolarPSA method with the FastICA and FastPSA methods just for the ICA recovery step (corresponding to lines~\ref{line1}--\ref{line11} in Algorithm~\ref{algo}) for general random mixing matrices, that is, without LiNGAM structure. Our focus is on the influence of the skewness of sources on the performance. We initially also compared with simultaneous diagonalization of the third-order moment tensor, similar to JADE~\cite{Cardoso1994},~\cite[Chapter~11]{ICA}, which is another well established ICA method, but we found it to perform worse than the other methods and therefore omit it here. In the second experiment, we restrict to random LiNGAM models and include the additional permutation step for finding the weight matrix. We evaluate the numerical errors of the recovered weight matrix and analyze the causal graph reconstruction accuracy of the algorithms.

All experiments have been conducted using MATLAB R2025b on a machine equipped with an Intel Core i5-1235U processor and 16GB of RAM. Tensor computations were performed using Tensor Toolbox v3.7~\cite{tensorToolbox}. The implementation was designed to evaluate the numerical behavior of the method and was not optimized for computational performance. Lastly, all algorithms, in particular Algorithm~\ref{algo}, used $N_{\max} = 10$ iterations for finding the ODECO decomposition, without additional stopping criterion. For FastPSA, this means we perform $N_{\max} = 10$ iterations before each deflation step. 

\subsection{Influence of empirical error on ICA step}
\label{sec experiment empirical error}

In this experiment we consider a random mixing matrix $\mathbf{A} \in \mathbb R^{n \times n}$ with entries from a standard normal distribution. We then generate $m$ samples $\mathbf x^{(i)} = \mathbf{A} \boldsymbol{\varepsilon}^{(i)}$, $i = 1,\dots,m$, from random source vectors $\boldsymbol{\varepsilon}^{(i)}$. The entries of each source vector are drawn independently according to
\[
\varepsilon = (2b - 1)(e-1)
\]
where $e \sim \mathrm{Exp}(1)$ follows an exponential distribution ($e \ge 0$) with rate parameter $\lambda = 1$, and $b \sim \mathrm{Be}(p)$ follows a Bernoulli distribution ($b \in \{0,1\}$) with parameter $p$. This particular choice allows us to investigate the dependence on third moments. In fact, the $\varepsilon$ have zero mean and the third moment can be prescribed to
\[
\mu_3(\varepsilon) = \gamma \in [-2,2]
\]
by choosing $p = \frac{1}{2} + \frac{\gamma}{4}$. Notably, changing $\gamma$ does not alter the even moments. Indeed, since $\E[\varepsilon^q] = \E[(2b-1)^q]\E[(e-1)^q] = \E[(e-1)^q]$ for even $q$, all even moments are identical to those of the centered $\mathrm{Exp(1)}$ distribution. In particular, for any $p$ the variance and fourth cumulant stay constant at values $\mu_2(\varepsilon) = 1$ and $\kappa_4(\varepsilon) = \mu_4(\varepsilon) - 3 \mu_2(\varepsilon)^2 = \frac{6}{\lambda^4} = 6$.

\begin{figure}[t]
    \centering
    \begin{minipage}{0.32\textwidth}
        \centering
        \includegraphics[width=\linewidth]{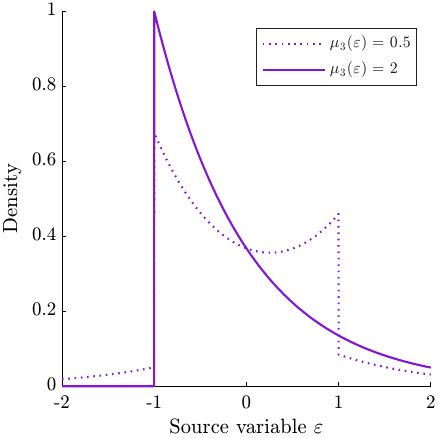}
    \end{minipage}
    \hfill
    \begin{minipage}{0.32\textwidth}
        \centering
        \includegraphics[width=\linewidth]{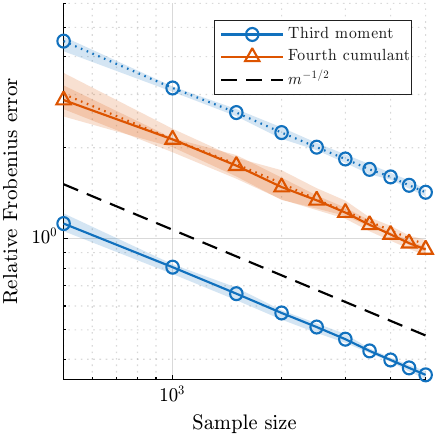}
    \end{minipage}
    \hfill
    \begin{minipage}{0.32\textwidth}
        \centering
        \includegraphics[width=\linewidth]{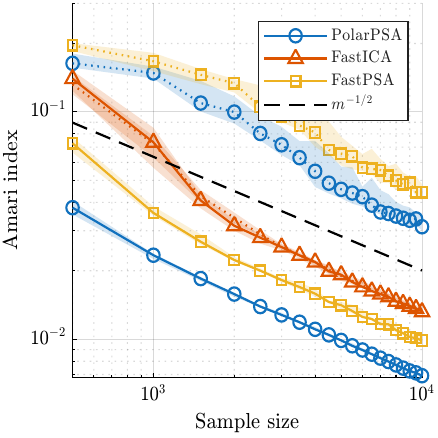}
    \end{minipage}
    \caption{Source densities (left), relative Frobenius errors of the empirical tensors (middle) and Amari index of the estimated mixing matrices (right). The errors and Amari index are functions of the sample size $m$ for a fixed matrix size $n=40$. The curves represent the mean over 10 runs and the shaded areas correspond to the interquartile range (IQR). Solid lines: higher skewness, dotted lines: lower skewness. The dashed black line shows the $m^{-1/2}$ rate.}
    \label{fig: exp 1.1}
\end{figure}

We consider the two scenarios $\mu_3(\varepsilon) = \gamma = 0.5$ (lower skewness) and $\mu_3(\varepsilon) = \gamma = 2$ (higher skewness). The corresponding source densities for $\varepsilon$ are plotted in Figure~\ref{fig: exp 1.1}(left). As expected from the discussion in Section~\ref{sec statistical error bounds}, changing only the skewness affects the empirical approximation error of the third-order moment tensor, but less so the approximation of the cumulant tensor. This can be nicely seen in Figure~\ref{fig: exp 1.1}(middle), where the dotted lines correspond to lower skewness and the solid lines to higher skewness. The plots are for $n=40$ and show the relative Frobenius errors $\norm{\widehat{\mathcal{T}}^{(3)} - \mathcal{T}^{(3)}}_F / \norm{\mathcal{T}^{(3)}}_F$ and $\norm{\widehat{\mathcal{C}}^{(4)} - \mathcal{C}^{(4)}}_F / \norm{\mathcal{C}^{(4)}}_F$ for increasing sample sizes $m$ and averaged over ten repetitions of the experiment. Note that the exact third moments and fourth cumulants are available since we exactly know the distribution of sources.

We then apply the different ICA algorithms for recovering the mixing matrix $\mathbf A$. Notably, for the PolarPSA algorithm we only execute lines~\ref{line1}--\ref{line11} of Algorithm~\ref{algo}. We compare with the similar FastPSA method (which extracts single components via deflation) and the cumulant based FastICA method. All these methods output an estimated version $\widehat{\mathbf{B}}$ of the true mixing matrix up to column permutation and scaling. To compare the results hence requires a performance measure which is invariant under these operations. For invertible matrices, a commonly used quantity in ICA is the (normalized) \emph{Amari index}, see~\cite[Section~14.4.1]{ICA} and~\cite[Section~5.1]{Szabo:2007} for the normalized version. For two invertible $n \times n$ matrices it is defined~as
\begin{equation*}
    \AI(\widehat{\mathbf{B}}, \mathbf{A}) \coloneqq \frac{1}{2n(n-1)} \left[ \sum_{i=1}^n \left( \sum_{j=1}^n \frac{\abs{\mathbf{G}_{ij}}}{\max_k\abs{\mathbf{G}_{ik}}} -1 \right) + \sum_{j=1}^n \left( \sum_{i=1}^n \frac{\abs{\mathbf{G}_{ij}}}{\max_k\abs{\mathbf{G}_{kj}}} -1 \right) \right]
\end{equation*}
where $\mathbf{G} = \mathbf{A}^{-1} \widehat{\mathbf{B}}$. Note that $0 \leq \AI(\widehat{\mathbf{B}}, \mathbf{A}) \leq 1$ and $\AI(\widehat{\mathbf{B}}, \mathbf{A}) = 0$ if and only if $\widehat{\mathbf{B}}$ matches~$\mathbf{A}$ up to column permutation and scaling.

Results are shown in Figure~\ref{fig: exp 1.1}(right) which plots the obtained Amari index for the different methods as the sample size $m$ increases, and averaged over ten runs. The data is the same as in Figure~\ref{fig: exp 1.1}(middle). We can see that the performance of the ICA algorithms shows the same pattern as the empirical approximation errors themselves: while the cumulant based FastICA remains essentially unaffected by a change of skewness, the third moment based methods PolarPSA and FastPSA perform much better for higher skewness, eventually outperforming FastICA. This supports our general reasoning that in scenarios with high skewness, the third moment based ICA methods provide a valuable alternative to the standard cumulant approaches. In the numerical settings considered here, PolarPSA consistently achieved lower reconstruction errors than FastPSA. One might speculate that the simultaneous HOPM with optimal orthogonalization through the polar decomposition is more robust with regard to initialization than an iterative deflation procedure as in FastPSA. Since the empirical tensors (after whitening) do not have an exact ODECO decomposition, the fixed point iterations may have many stationary points.

\subsection{Application to LiNGAM}
\label{sec application to LiNGAM}

In the second experiment we consider the estimation of LiNGAM models using ICA as a part of the procedure. This approach is also known as ICA-LiNGAM~\cite{shimizu:2011}. We compare the same methods as in the previous experiment for the ICA part, but followed by an additional permutation and scaling procedure for recovering the particular form~\eqref{eq mixing matrix} of the mixing matrix in LiNGAM (lines~\ref{line12}--\ref{line14} of Algorithm~\ref{algo}). This procedure is the same for all methods and seeks a perfect matching between column and row indices. However, due to the empirical error, the output of the ICA is not exactly of the form~\eqref{eq mixing matrix}. In particular, the estimation error prevents exact zeros and hence leads to ambiguities in finding a perfect matching (in the exact case we only have one perfect matching). The proposed algorithm in~\cite{shimizu:2006}, which we also employ, searches for the minimal cost perfect matching as explained in Section~\ref{subsection recovery LiNGAM}. 

In addition, in LiNGAM recovery, one is not only interested in the approximate values of the weights $\lambda_{ij}$, but also (and perhaps even more) in the correct prediction of the sparsity pattern of the weight matrix $\boldsymbol{\Lambda}$, because it encodes the DAG under the assumed LiNGAM. Therefore, in addition to the relative Frobenius error of the recovered weight matrices, we will focus on the \emph{sparsity pattern recovery accuracy} (Acc.) as an additional error measure, which we define as the percentage of correctly identified entries (zero vs.~non-zero) in the weight matrix. The prediction of the sparsity pattern from the actually computed weight matrix $\widehat{\boldsymbol{\Lambda}}$ depends on a threshold $\tau > 0$ in the sense that a value in $\widehat{\boldsymbol{\Lambda}}$ is identified as zero if it lies within a $\tau$-ball around zero. The accuracy hence takes values between zero and one. A value of $\mathrm{Acc.} = 1$ means that the original sparsity pattern is completely recovered. Obviously, it depends on the number $m$ of samples (that is, the empirical error) as well as on the magnitudes of the original weights $\lambda_{ij}$ (which might be unknown), how well a particular choice of $\tau$ works for the prediction. Small in modulus values $\lambda_{ij}$ might be missed when $\tau$ is too large, even if the empirical error is small. Conversely, if $\tau$ is too small, then non-existent edges may be predicted simply due to the empirical error. 

In the first part of this experiment, we consider the five-node DAG with the sparsity pattern introduced in Example~\ref{example: five node DAG}. To focus on the accuracy of the sparsity pattern recovery we draw the non-zero coefficients $\lambda_{21}, \lambda_{51}, \lambda_{32}, \lambda_{24}, \lambda_{34}$ independently and uniformly from $\{ -1, 1 \}$ for simplicity. Once the weights are fixed, $m$ observations $\mathbf x^{(i)}$ are sampled from sources with higher third moment $\mu_3(\varepsilon) = 2$ according to the same distribution as in Section~\ref{sec experiment empirical error}. In Table~\ref{tab: exp2.1}, we show the relative Frobenius error of $\widehat{\boldsymbol{\Lambda}}$ and its sparsity pattern accuracy over the various methods and sample sizes for a single run. For completeness, we also compared with the DirectLiNGAM~\cite{shimizu:2011} method as mentioned in the introduction. For all sample sizes $m$ we took $\tau = 0.2$ for predicting the sparsity pattern. As can be seen, the accuracy increases for larger sample sizes and, as expected, DirectLINGAM yields the best results overall. Among the ICA-based methods, PolarPSA achieves the best results across all tested sample sizes $m$.

\begin{figure}[t]
    \centering
    \includegraphics[width=0.7\linewidth]{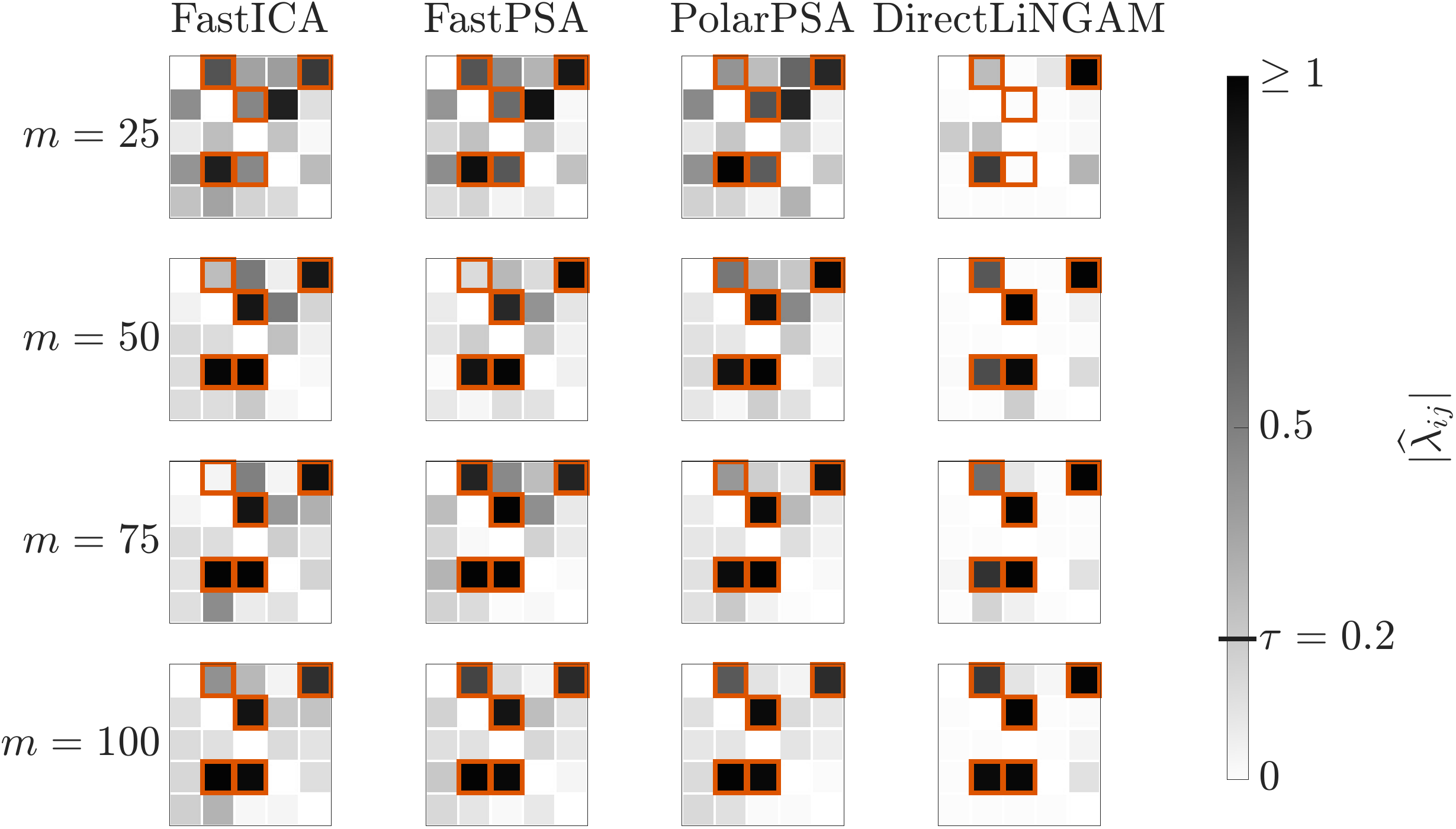}
    \caption{Illustration of the recovered weight matrices for the same data as in Table~\ref{tab: exp2.1}.}
    \label{fig: exp 2.1}
\end{figure}

Figure~\ref{fig: exp 2.1} provides a visualization for the results of Table~\ref{tab: exp2.1}. The columns correspond to the respective estimation method and the rows to the sample size $m$. Each $5 \times 5$ grid visualizes the estimated adjacency matrix, with the orange rectangles indicating the correct edges (non-zero coefficients) in the ground truth DAG. The grayscale ranges from light to dark gray, representing the absolute values of the corresponding estimated coefficient $\widehat{\lambda}_{ij}$ from $0$ to~$1$. For better readability, the diagonal entries are marked in white. Although this illustration is admittedly qualitative, we can essentially see that among the ICA-methods the third-moment based PSA variants need fewer samples than FastICA for sufficiently accurate results.

\begin{table}[t]
    \centering
    \resizebox{\linewidth}{!}{\begin{tabular}{c cc cc cc cc}
    & \multicolumn{2}{c}{FastICA}
    & \multicolumn{2}{c}{FastPSA}
    & \multicolumn{2}{c}{PolarPSA} 
    & \multicolumn{2}{c}{DirectLiNGAM} \\
    \cmidrule(lr){2-3}
    \cmidrule(lr){4-5}
    \cmidrule(lr){6-7}
    \cmidrule(lr){8-9}
    {$m$}
    & {Rel. Frob. error} & {Acc.}
    & {Rel. Frob. error} & {Acc.}
    & {Rel. Frob. error} & {Acc.} 
    & {Rel. Frob. error} & {Acc.}  \\
    \midrule
    $25$ & \num{1.11e+00} & \num{0.50} & \num{1.10e+00} & \num{0.60} & \num{9.09e-01} & \num{0.60} & \textbf{\num[text-series-to-math]{7.48e-01}} & \textbf{\num[text-series-to-math]{0.80}} \\
    $50$ & \num{5.18e-01} & \num{0.80} & \num{4.88e-01} & \num{0.80} & \num{3.81e-01} & \num{0.85} & \textbf{\num[text-series-to-math]{2.40e-01}} & \textbf{\num[text-series-to-math]{1.00}} \\
    $75$ & \num{6.22e-01} & \num{0.75} & \num{3.97e-01} & \num{0.75} & \num{3.43e-01} & \num{0.90} & \textbf{\num[text-series-to-math]{2.50e-01}} & \textbf{\num[text-series-to-math]{1.00}} \\
    $100$ & \num{3.93e-01} & \num{0.80} & \num{2.69e-01} & \num{0.90} & \num{2.37e-01} & \textbf{\num[text-series-to-math]{1.00}} & \textbf{\num[text-series-to-math]{1.26e-01}} & \textbf{\num[text-series-to-math]{1.00}} \\
    \bottomrule
    \end{tabular}}
    \caption{Relative Frobenius error and sparsity pattern reconstruction accuracy over the sample size $m$ and the different methods for the five-node example DAG from Example~\ref{example: five node DAG}. Best results highlighted in bold.}
    \label{tab: exp2.1}
\end{table}

While DirectLiNGAM achieves the best results in terms of the relative Frobenius error and sparsity pattern accuracy for small graphs, it quickly becomes computationally expensive for increasing graph sizes $n$, especially when compared to the ICA-based methods, as already illustrated in~\cite[Section~4, Table~2]{shimizu:2011}. To demonstrate this, we compare DirectLiNGAM with the proposed PolarPSA method (all ICA methods have similar cost) for random LiNGAM instances of various sizes. Specifically, the weight matrices~$\boldsymbol{\Lambda}$ are generated as follows. We start from a strictly lower triangular $n \times n$ matrix where the non-zero coefficients are drawn uniformly from $[ -1, -0.1 ] \cup [0.1, 1]$. Every non-zero entry is then set to zero with probability $0.5$. Finally, a random relabeling of vertices is performed by applying a congruence transform with a random permutation matrix. We then generate $m = 2000$ random observations $\mathbf x^{(i)}$ from the LiNGAM model~\eqref{eq ICA} with sources $\varepsilon$ coming again from the shifted exponential distribution with higher third moment $\mu_3(\varepsilon) = 2$ as in Section~\ref{sec experiment empirical error}. Since by construction $\abs{\lambda_{ij}} \ge 0.1$ for the non-zero weights, we choose the parameter for identifying the sparsity pattern to $\tau = 0.1$. (In a more realistic scenario this information might not be available of course). As can be observed in Table~\ref{tab: exp2.4}, PolarPSA has significantly shorter computational runtimes than DirectLiNGAM across all tested graph sizes. Therefore, since in the following we are interested in larger values of $n$, we proceed with the ICA methods only.

\begin{table}[t]
    \centering
    \begin{tabular}{c ccc ccc}
    & \multicolumn{3}{c}{PolarPSA} 
    & \multicolumn{3}{c}{DirectLiNGAM} \\
    \cmidrule(lr){2-4}
    \cmidrule(lr){5-7}
    {Graph size}
    & {Rel. Frob. error} & {Acc.} & {Runtime $[s]$}
    & {Rel. Frob. error} & {Acc.} & {Runtime $[s]$} \\
    \midrule
    $20$ & \num{1.09e-01} & \textbf{\num[text-series-to-math]{0.97}} & \textbf{\num[text-series-to-math]{2.30e-03}} & \textbf{\num[text-series-to-math]{7.67e-02}} & \num{0.97} & \num{1.37e-01}\\
    $40$ & \num{1.45e-01} & \num{0.96} & \textbf{\num[text-series-to-math]{5.98e-03}} & \textbf{\num[text-series-to-math]{9.84e-02}} & \textbf{\num[text-series-to-math]{0.97}} & \num{1.00e+00}\\
    $60$ & \num{1.75e-01} & \num{0.94} & \textbf{\num[text-series-to-math]{1.57e-02}} & \textbf{\num[text-series-to-math]{1.14e-01}} & \textbf{\num[text-series-to-math]{0.96}} & \num{4.96e+00}\\
    $80$ & \num{2.05e-01} & \num{0.92} & \textbf{\num[text-series-to-math]{2.24e-02}} & \textbf{\num[text-series-to-math]{1.30e-01}} & \textbf{\num[text-series-to-math]{0.96}} & \num{1.06e+01}\\
    $100$ & \num{2.43e-01} & \num{0.89} & \textbf{\num[text-series-to-math]{3.81e-02}} & \textbf{\num[text-series-to-math]{1.42e-01}} & \textbf{\num[text-series-to-math]{0.95}} & \num{2.29e+01}\\
    \bottomrule
    \end{tabular}
    \caption{Relative Frobenius error, sparsity pattern reconstruction accuracy and computational runtime over the graph size $n$ for random LiNGAM models with $m=2000$. All values are averaged over $20$ runs. Best results highlighted in bold.}
    \label{tab: exp2.4}
\end{table}

In particular, in the third part of this experiment we are interested in the influence of the sample size $m$ on the sparsity pattern recovery accuracy. We test all three ICA-based methods on a random LiNGAM instance with $n=100$, that is, the underlying causal graph contains $100$ nodes. The weight matrix~$\boldsymbol{\Lambda}$ is generated randomly as before with weights in $[ -1, -0.1 ] \cup [0.1, 1]$ and $m$ observations are sampled from the model using high skewness sources. We again choose the threshold $\tau = 0.1$ for identifying zeros based on our prior knowledge. The averaged results for $20$ executions are shown in Table~\ref{tab: exp2.2} for different values of $m$. As can be observed, the accuracy generally improves for all methods as the sample size increases. Notably, due to the choice of distribution of the sources (centered exponential, high skewness), PolarPSA yields the highest accuracy and lowest error among the considered methods.

The final part of the LiNGAM experiments concerns the influence of the magnitude $\abs{\lambda_{ij}}$ of the weights. Due to the DAG structure, even a small increase in the magnitude of the coefficients can lead to a drastic increase in the condition number of the corresponding mixing matrix $(\mathbf I - \boldsymbol{\Lambda})^{-1}$. It is therefore reasonable to suspect that the condition number affects the recovery error and accuracy. In this final experiment, we follow the same procedure for generating random LiNGAM instances, with the only difference that now we choose the $\lambda_{ij}$ randomly in intervals $[-\lambda^*,-0.1] \cup [0.1,\lambda^*]$. We fix a sample size $m=5000$, which for $\lambda^*=1$ already gave very good accuracies in the previous part. However, as can be seen from Table~\ref{tab: exp2.3}, the accuracies decrease with increasing weight magnitudes. In this setup, PolarPSA and other skewness based approaches seem to retain an advantage when the mixing matrix becomes highly ill-conditioned. This effect is not covered by the theoretical results in Section~\ref{sec statistical error bounds} and might merit future investigations.

\begin{table}[t]
    \centering
    \begin{tabular}{c cc cc cc}    
    & \multicolumn{2}{c}{FastICA}
    & \multicolumn{2}{c}{FastPSA}
    & \multicolumn{2}{c}{PolarPSA} \\
    \cmidrule(lr){2-3}
    \cmidrule(lr){4-5}
    \cmidrule(lr){6-7}  
    {Sample size}
    & {Rel. Frob. error} & {Acc.}
    & {Rel. Frob. error} & {Acc.} 
    & {Rel. Frob. error} & {Acc.}  \\
    \midrule
    $1000$ & \num{1.63e+00} & \num{0.43} & \num{1.27e+00} & \num{0.52} & \textbf{\num[text-series-to-math]{9.25e-01}} & \textbf{\num[text-series-to-math]{0.63}} \\
    $2000$ & \num{1.52e+00} & \num{0.45} & \num{5.11e-01} & \num{0.75} & \textbf{\num[text-series-to-math]{2.39e-01}} & \textbf{\num[text-series-to-math]{0.90}} \\
    $3000$ & \num{1.27e+00} & \num{0.52} & \num{3.30e-01} & \num{0.85} & \textbf{\num[text-series-to-math]{1.83e-01}} & \textbf{\num[text-series-to-math]{0.95}} \\
    $4000$ & \num{8.21e-01} & \num{0.66} & \num{2.44e-01} & \num{0.90} & \textbf{\num[text-series-to-math]{1.55e-01}} & \textbf{\num[text-series-to-math]{0.97}} \\
    $5000$ & \num{4.59e-01} & \num{0.78} & \num{2.25e-01} & \num{0.93} & \textbf{\num[text-series-to-math]{1.39e-01}} & \textbf{\num[text-series-to-math]{0.98}} \\
    $6000$ & \num{3.10e-01} & \num{0.85} & \num{1.99e-01} & \num{0.95} & \textbf{\num[text-series-to-math]{1.25e-01}} & \textbf{\num[text-series-to-math]{0.99}} \\
    \bottomrule
    \end{tabular}
    \caption{Relative Frobenius error and sparsity pattern reconstruction accuracy over the different sample size $m$ and methods for random LiNGAM models with $n=100$. All values are averaged over $20$ runs. The best results are highlighted in bold.}
    \label{tab: exp2.2}
\end{table}

\begin{table}[t]
    \centering
    \resizebox{\linewidth}{!}{\begin{tabular}{cc cc cc cc}
    && \multicolumn{2}{c}{FastICA}
    & \multicolumn{2}{c}{FastPSA}
    & \multicolumn{2}{c}{PolarPSA} \\
    \cmidrule(lr){3-4}
    \cmidrule(lr){5-6}
    \cmidrule(lr){7-8}  
    {$\lambda^*$} & {$\kappa(\mathbf{A})$}
    & {Rel. Frob. error} & {Acc.}
    & {Rel. Frob. error} & {Acc.} 
    & {Rel. Frob. error} & {Acc.}  \\
    \midrule
    $1$ & \num{2.46e+04} & \num{4.87e-01} & \num{0.77} & \num{2.18e-01} & \num{0.92} & \textbf{\num[text-series-to-math]{1.37e-01}} & \textbf{\num[text-series-to-math]{0.96}} \\
    $1.5$ & \num{2.17e+07} & \num{8.93e-01} & \num{0.68} & \num{5.30e-01} & \num{0.83} & \textbf{\num[text-series-to-math]{1.59e-01}} & \textbf{\num[text-series-to-math]{0.93}} \\
    $2$ & \num{1.88e+10} & \num{1.06e+00} & \num{0.63} & \num{9.03e-01} & \num{0.75} & \textbf{\num[text-series-to-math]{7.28e-01}} & \textbf{\num[text-series-to-math]{0.84}} \\
    $2.5$ & \num{1.13e+15} & \num{1.06e+00} & \num{0.62} & \num{9.88e-01} & \num{0.70} & \textbf{\num[text-series-to-math]{9.08e-01}} & \textbf{\num[text-series-to-math]{0.77}} \\
    $3$ & \num{2.50e+18} & \num{1.20e+00} & \num{0.52} & \num{1.14e+00} & \num{0.58} & \textbf{\num[text-series-to-math]{1.11e+00}} & \textbf{\num[text-series-to-math]{0.63}} \\
    \bottomrule
    \end{tabular}}
    \caption{Relative Frobenius error and sparsity pattern reconstruction accuracy over an increasing coefficient interval $[-\lambda^*,-0.1] \cup [0.1,\lambda^*]$ for random LiNGAM models with $n=100$ and $m=5000$. All values are averaged over $20$ runs. The best results are highlighted in bold.}
    \label{tab: exp2.3}
\end{table}

\section{Conclusion}

This work proposed the PolarPSA method for estimating the weight matrix of linear acyclic causal models with many observables based on ICA. The algorithm computes an ODECO decomposition of the whitened third-order moment tensor using a simultaneous HOPM and then exploits the specific structure of the DAG to recover the causal graph of the model. We compared this algorithm with established ICA methods and derived theoretical error bounds for the empirical moment and cumulant tensors. The numerical experiments suggest that our approach outperforms the compared methods when the magnitudes of the third moments are sufficiently large. Furthermore, the error estimates indicate a dependence of the (relative) error bounds on the condition number of the mixing matrix, which is particularly interesting in the LiNGAM setting, where the conditioning is highly sensitive to increasing magnitudes of the model coefficients. For future work, it would be interesting to further investigate the influence of the condition number and to derive explicit error bounds for the estimated factor matrix, rather than only for the estimated tensors. Another possible direction for future work would be to explore the theoretical analysis of the proposed method to models containing cycles in the underlying graph, or to relax the independence assumption on the sources.

\vspace{1em}

\paragraph{Acknowledgments} Generative AI tools were used to assist with grammar and language editing, literature searches, verification of mathematical correctness, and coding of numerical experiments. All AI-assisted content was reviewed and verified by the authors, who take full responsibility for the accuracy, integrity, and final content of the manuscript. The work of A.U. was supported by the Deutsche Forschungsgemeinschaft (DFG, German Research Foundation) – Projektnummer 506561557.

\small
\bibliography{Literature}
\bibliographystyle{abbrv}

\end{document}